\documentclass[reqno,letterpaper,12pt]{amsart}
\usepackage{graphicx}
\usepackage{amsmath,amsfonts,amssymb,amsthm,mathtools,mathrsfs,xcolor}
\usepackage[margin=1in]{geometry}

\usepackage[url=false,doi=false,isbn=false]{biblatex}
\def\Z{\mathbb{Z}}
\def\Q{\mathbb{Q}}
\def\R{\mathbb{R}}
\def\H{\mathbb{H}}

\def\C{\mathbb{C}}

\def\SL{{\rm SL}}
\def\PSL{{\rm PSL}}
\def\GL{{\rm GL}}
\def\Mp{{\rm Mp}}
\def\e{\mathfrak e}
\def\g{\mathfrak g}

\newcommand{\pfrac}[2]{\left(\frac{#1}{#2}\right)}

\newcommand{\ptfrac}[2]{\left(\tfrac{#1}{#2}\right)}
\newcommand{\pMatrix}[4]{\left(\begin{matrix}#1 & #2 \\ #3 & #4\end{matrix}\right)}
\renewcommand{\pmatrix}[4]{\left(\begin{smallmatrix}#1 & #2 \\ #3 & #4\end{smallmatrix}\right)}
\renewcommand{\bar}[1]{\overline{#1}}

\renewcommand{\sl}{\big|}
\renewcommand{\tilde}{\widetilde}

\DeclareMathOperator{\sgn}{sgn}
\DeclareMathOperator*{\Res}{Res}
\DeclareMathOperator{\re}{Re}
\DeclareMathOperator{\im}{Im}
\DeclareMathOperator{\Tr}{Tr}

\DeclareMathOperator{\Shim}{Shim}
\DeclareMathOperator{\cs}{cs}

\def\ep{\varepsilon}

\newtheorem{theorem}{Theorem}[section]
\newtheorem*{theorem*}{Theorem}
\newtheorem{lemma}[theorem]{Lemma}

\newtheorem{proposition}[theorem]{Proposition}

\theoremstyle{remark}
\newtheorem*{remark}{Remark}

\numberwithin{equation}{section}

\mathtoolsset{showonlyrefs}

\title{A Katok--Sarnak formula for odd and even Maass forms}
\author{Nickolas Andersen, Vaibhav Kalia, and Balesh Kumar}
\date{\today}

\begin{document}

\begin{abstract}
The Katok–Sarnak formula relates Fourier coefficients of Maass forms of weight 1/2 to sums of CM values or cycle integrals of an even Maass form $\varphi$ of weight $0$. 
For odd $\varphi$ these sums vanish by symmetry. 
We prove a Katok–Sarnak formula for Hecke–Maass newforms of arbitrary level $N$ that treats even and odd $\varphi$ uniformly. 
The half-integral weight forms are vector-valued, transforming under the Weil representation attached to a rank one lattice whose sign matches the parity of $\varphi$. 
As a corollary we obtain a Kohnen–Zagier type formula for $\varphi$ of either parity.
\end{abstract}

\maketitle

\section{Introduction}

Waldspurger's remarkable theorem \cite{waldspurger} relates the Fourier coefficients of a half-integral weight automorphic form $g$ to twisted central $L$-values of the integral weight form paired with $g$ under the Shimura correspondence.
While Waldspurger's result is very general, its proof is quite difficult, as is the determination of the exact proportionality constant relating the half-integral weight coefficients with the $L$-values.
In the case of holomorphic cusp forms on $\Gamma_0(4)$, the Shimura lift is essentially an isomorphism \cite{kohnen-level-4} from the Kohnen plus space of weight $k+\frac 12$ to the full space of weight $2k$ cusp forms for $\SL_2(\Z)$.
This allowed Kohnen and Zagier \cite{kz} to prove an explicit form of Waldspurger's theorem in a reasonably simple way.
For this reason, explicit versions of Waldspurger's theorem (such as those for other groups or for Maass forms) are often called Kohnen--Zagier formulas.
A very general Kohnen--Zagier formula for Maass forms was proved by Baruch and Mao in \cite{baruch-mao}.

In one special case, the Kohnen--Zagier formula for Maass cusp forms is an immediate consequence of a result of Katok and Sarnak \cite{ks}.
The Katok--Sarnak formula relates the Fourier coefficients of a Maass cusp form $\psi$ of weight $1/2$ on $\Gamma_0(4)$ in Kohnen's plus space to quadratic traces of the Shimura lift $\varphi$ of $\psi$.
The Fourier expansion of $\psi$ has the form
\begin{equation}
    \psi(z) = \sum_{0\neq n\equiv 0,1(4)} b_\psi(n) W_{\frac 14\sgn(n), {ir}}(4\pi|n|y)e(nx),
\end{equation}
where $W_{\kappa,\mu}$ is the $W$-Whittaker function and $r$ is the spectral parameter of $\psi$, i.e.~$\frac{1}{4}+r^2$ is its Laplace eigenvalue.
The Shimura lift of $\psi$ is a Maass cusp form $\varphi$ of weight $0$ on $\SL_2(\Z)$ with spectral parameter $2r$ satisfying $\varphi(-\bar z) = \varphi(z)$ (i.e.~$\varphi$ is even).
Let $d\equiv 0,1\pmod{4}$ be a discriminant.
Quadratic traces of $\varphi$ of discriminant $d$ are sums over equivalence classes of quadratic forms in $\SL_2(\Z)\backslash \mathscr Q_d$, where  
\begin{equation}
    \mathscr Q_d = \left\{ Q(x,y)=ax^2+bxy+cy^2 : a,b,c\in \Z, b^2-4ac=d, \text{ and } a>0 \text{ if } d<0 \right\}.
\end{equation}
Each summand involves either the unique $z_Q$ in the upper half-plane $\mathbb H$ satisfying $Q(z_Q,1)=0$ (when $d<0$), or a hyperbolic geodesic $C_Q$ in $\mathbb H$ (when $d>0$). 
The geodesic $C_Q$ has finite length if and only if $d$ is not a perfect square (see Section~\ref{sec:traces} for details).

\begin{theorem*}[Katok--Sarnak \cite{ks}]
Suppose that $\varphi$ is an even Hecke Maass cusp form and let $d$ be a fundamental discriminant. Then
\begin{equation} \label{eq:katok-sarnak}
    12\sqrt{\pi}|d|^{\frac34} \sum_{\psi}\frac{\overline{b_\psi(1)}b_\psi(d)}{\langle \psi, \psi \rangle} = \frac{1}{\langle \varphi,\varphi \rangle} \sum_{Q\in \SL_2(\Z)\backslash \mathscr Q_d}
    \begin{dcases}
        \frac{2\sqrt\pi \,\varphi(z_Q)}{\omega_Q} & \text{ if }d<0, \\
        \int_{C_Q} \varphi(z) \frac{|dz|}{y} & \text{ if }d>0,
    \end{dcases}
\end{equation}
where $\omega_Q$ is the order of the stabilizer of $Q$ in $\PSL_2(\Z)$ and $\sum_\psi$ runs over an orthogonal basis of Maass cusp forms of weight $1/2$ whose Shimura lift is $\varphi$.
\end{theorem*}

When $d=1$, there is exactly one class of quadratic forms, namely $Q(x,y)=xy$, and the corresponding geodesic is simply the upper half of the imaginary axis.
Thus the right-hand side of \eqref{eq:katok-sarnak} evaluates to a multiple of $L(\frac 12, \varphi)$, and this yields the Kohnen--Zagier formula for Maass forms in the case $d=1$.

The assumption that $\varphi$ is even is essential in \eqref{eq:katok-sarnak}. 
If $Q=[a,b,c]$, let $Q'=[a,-b,c]$. 
Then $z_{Q'}=-\overline{z_Q}$, and $C_{Q'}$ is the mirror image of $C_Q$ across the imaginary axis, with opposite orientation. 
Thus the symmetry $Q\mapsto Q'$ forces the right-hand side of \eqref{eq:katok-sarnak} to vanish if $\varphi$ is odd, i.e.~$\varphi(-\overline z)=-\varphi(z)$.

The main purpose of this paper is to prove a Katok--Sarnak formula that is also meaningful for odd forms. 
At level $1$ the obstruction above is unavoidable. 
For higher levels, however, the relevant quadratic forms split into $\Gamma_0(N)$-invariant families according to the
residue class of the middle coefficient modulo $2N$, and $Q\mapsto Q'$ moves from one family to another. 
This is why our main result, Theorem~\ref{thm:main-katok-sarnak}, can treat the odd and even cases uniformly.

Bir\'o \cite{biro} generalized the Katok--Sarnak formula \eqref{eq:katok-sarnak} to arbitrary level $N$, and allowing for more general products of coefficients $\overline{b(D)}b(d)$, where $d,D>0$ and $D$ is fundamental. 
For $N=1$ Bir\'o's generalization reads
\begin{equation} \label{eq:biro-intro}
    12 \sqrt \pi |dD|^{\frac 34} \sum_{\psi} \frac{\overline{b_\psi(D)}b_\psi(d)}{\langle \psi,\psi \rangle} = \frac{1}{\langle \varphi,\varphi \rangle} \sum_{Q\in \SL_2(\Z)\backslash \mathscr Q_{dD}} \chi_D(Q) \int_{C_Q} \varphi(z) \frac{|dz|}{y},
\end{equation}
where $\chi_D$ is the generalized genus character defined in \eqref{eq:chi-D-def} below.
As Bir\'o notes, both sides of his formula vanish when $\varphi$ is odd, for
every level $N$.
Recently Imamo\u{g}lu, L\"ageler, and T\'oth \cite{ILT}, building on work of Duke, Imamo\u{g}lu, and T\'oth \cite{DIT-Geom}, generalized the Katok--Sarnak formula to higher weights, including all three cases (1) $dD<0$, (2) $d,D>0$, and (3) $d,D<0$,  assuming that $N$ is odd and $\varphi$ is even.

In another direction, Gross, Kohnen, and Zagier \cite[p.~525]{GKZ} proved an analogue of \eqref{eq:katok-sarnak}--\eqref{eq:biro-intro} for holomorphic Jacobi cusp forms, relating products of two Fourier coefficients of a Jacobi form of weight $k$ and index $m$ to traces of cycle integrals of its lift, a cusp form of weight $2k-2$ and level $m$ (and, as a corollary, a formula of Kohnen--Zagier type). 
The Hecke-equivariant lifting maps are due to Skoruppa and Zagier \cite{sz} in the holomorphic case and to Skoruppa \cite[Section~6]{skoruppa-dev} in the skew-holomorphic case (see also \cite[Theorem~3.2]{rsst}); the $L$-functions of the lifts have sign $-1$ and $+1$, respectively. Skoruppa \cite{skoruppa-exp} mentions that a similar theorem should hold for skew-holomorphic Jacobi forms.

Here we generalize the Katok--Sarnak formula to the setting of vector-valued Maass cusp forms transforming with the Weil representation attached to a rank-one lattice.
It is this vector-valued setting that allows us to treat even and odd cusp forms uniformly.
Via the theta decomposition of Jacobi forms, this is essentially equivalent to the setting of Jacobi Maass forms, specifically the space $\hat J_{k,m}^{\text{\emph{nh}}}$ defined in Section~4 of \cite{pitale}.
Very recently, Strathausen \cite{strathausen2026vector} used theta lifts to prove vector-valued Katok--Sarnak formulas for even forms of square-free level; here we treat forms of either parity and arbitrary level.
To state our results, we first fix some notation. 
See Section~\ref{sec:vector} for more details on the Weil representation and half-integral weight Maass cusp forms.

Fix an integer $N\geq 1$ and let $L$ denote the lattice $\Z$ equipped with the bilinear form $(x,y) = 2\ep Nxy$, where $\ep = \pm 1$.
Let $q(x)=\frac 12(x,x) = \ep N x^2$ denote the associated quadratic form.
The dual lattice is
\[
	L'=\{ x\in L\otimes \Q : (x,y) \in \Z \text{ for all }y\in L \} = \tfrac{1}{2N}\Z,
\]
and thus the discriminant group is $L'/L \cong \Z/2N\Z$.
It is convenient to identify $\mu \in \Z/2N\Z$ with the corresponding $\tilde \mu = \frac{\mu}{2N} \in L'/L$.
Let $\{\e_\mu : \mu \bmod 2N\}$ denote the standard basis of the vector space $\C[L'/L]$.
The Weil representation attached to $L$ is the unitary representation $\rho_L: \Mp_2(\Z) \to \GL(\C[L'/L])$ given by
\begin{align}
    \rho_L(T) \e_\mu &= e\pfrac{\ep \mu^2}{4N} \e_\mu, \\
    \rho_L(S) \e_\mu &= \frac{i^{-\ep/2}}{\sqrt{2N}} \sum_{\mu' \bmod 2N} e\left(-\frac{\ep \mu\mu'}{2N}\right) \e_{\mu'},
\end{align}
where $T,S$ are the usual generators of $\Mp_2(\Z)$.
Briefly, a vector-valued Maass cusp form of weight $k$ and type $\rho_L$ is a function $\psi:\mathbb H \to \C[L'/L]$ which is an eigenfunction of the hyperbolic Laplacian $\Delta_k$ decaying exponentially at $\infty$, and satisfying 
\[
    \psi\ptfrac{az+b}{cz+d} = \phi(z)^{2k} |\phi(z)|^{-2k} \rho_L(\mathfrak g) \psi(z)
\]
for all $\mathfrak g=(\pmatrix abcd,\phi)\in \Mp_2(\Z)$.
If $\psi$ is such a function having spectral parameter $r$ then it has a Fourier expansion of the form
\begin{equation} \label{eq:psi-fourier-intro}
    \psi(z) = \sum_{\mu \bmod 2N} \sum_{\substack{\mathfrak n \in \Z + q(\tilde \mu) \\ \mathfrak n\neq 0}} b_\mu(\mathfrak n) W_{\frac k2 \sgn {\mathfrak n}, {ir}}(4\pi |\mathfrak n|y) e(\mathfrak nx) \e_\mu.
\end{equation}
Throughout the paper, we will only consider Maass forms with real spectral parameter, i.e.~wherever $r$ appears, it is a real number.

A few special cases are of particular interest.
When $N=1$ and $\ep=1$ there is a natural isomorphism between these vector-valued Maass forms and scalar-valued Maass forms of weight $\frac 12$ on $\Gamma_0(4)$ transforming with the usual theta multiplier system, and satisfying Kohnen's plus space condition (see \cite[\S5]{ez} in the holomorphic case and \cite[\S4]{pitale} in the nonholomorphic case). 
Thus the results of this paper contain the original Katok--Sarnak formula.
When $N=6$ and $\ep=1$ the Weil representation is very closely related to the multiplier system for the Dedekind eta function (see \cite[\S3]{bruinier-ono} and \cite[\S3]{AAW}), so one can very easily obtain the main results of Section~3 of \cite{andersen-wu} from the theorems below.
Finally, Ramanujan's mock theta functions are components of vector-valued mock modular forms in the cases $\ep=-1$ and $N\in \{6,18,24,42,60\}$ (see \cite{andersen-anderson}).

Our first result gives a Shimura lift on vector-valued Maass cusp forms.
Suppose that $\psi$ in \eqref{eq:psi-fourier-intro} has weight $\frac 12$.
Let $D$ be a fundamental discriminant. 
Let $\rho\pmod{2N}$ be such that $D\equiv\rho^{2}\pmod{4N}$ and set 
$\mathfrak D = \frac{\ep D}{4N}$. 
Then define the Shimura lift of $\psi$ as
\[
{\rm Shim}_{D}^\rho\psi(z) = 2\sum_{n = 1}^\infty a_{D}(n)W_{0,2ir} (4\pi ny) \times 
\begin{cases}
    \cos(2\pi n x) & \text{ if } \ep = 1, \\
    i\sin(2\pi n x) & \text{ if } \ep = -1,
\end{cases}
\]
where
\begin{equation}\label{Shimura-Fourier-Coeff-def}
   a_{D}(n) = \sqrt{n}\sum_{u\mid n}\left(\frac{D}{u}\right) u^{-\frac32}
b_{\rho\frac{n}{u}}\left(\mathfrak D \, \frac{n^2}{u^2}\right).  
\end{equation}
This lift is, by construction, Hecke-equivariant (see Section~\ref{sec:scalar} for the definition of the weight zero Hecke operators $T_p$ and Section~\ref{sec:vector} for the definition of the weight $\frac 12$ Hecke operators $T_{p^2}$).

\begin{theorem}\label{thm:main-shimura}
    Suppose that $\psi$ is a Maass cusp form of weight $\frac 12$ and type $\rho_L$ with nonzero spectral parameter $r\in \R$. 
    Then $\varphi = \Shim_D^\rho \psi$ is a Maass cusp form of weight $0$ on $\Gamma_0(N)$ with spectral parameter $2r$ satisfying $\varphi(-\bar z) = \ep \varphi(z)$.
    Furthermore, for each prime $p$ with $p\nmid 2N$, if $T_{p^2}\psi = \lambda_p \psi$ then $T_p \varphi = \lambda_p \varphi$.
\end{theorem}

\begin{remark}
    In the case $\ep=-1$, the space of holomorphic vector-valued modular forms $M_k(\rho_L)$ is isomorphic to the space of holomorphic Jacobi forms $J_{k+1/2,N}$ (see \cite[\S5]{ez}).
    The other case, $\ep=1$, corresponds to skew-holomorphic Jacobi forms.
    Thus Theorem~\ref{thm:main-shimura} is an exact analogue of the corresponding results in \cite{skoruppa-dev,sz}.
\end{remark}

We turn now to the Katok--Sarnak formula.
 Let $\mathcal Q_d$ denote\footnote{We have chosen to suppress $N$ from the notation because it is fixed throughout the paper.} the subset of $\mathscr Q_d$ consisting of quadratic forms $Q=[Na,b,c]$.
Then $d\equiv b^2 \pmod {4N}$.
The action of $\Gamma=\Gamma_0(N)$ on a quadratic form $[Na,b,c]$ in $\mathcal Q_{d}$ leaves the value of $b\bmod 2N$ fixed.
Let $\mathcal{Q}^\rho_{d}$ be the subset of $\mathcal Q_{d}$ having the added restriction $b\equiv \rho \pmod{2N}$. 
With $D$ still a fundamental discriminant, suppose that $d$ is a discriminant, that $d,D$ are both squares modulo $4N$, and that $\rho^2 \equiv dD \pmod{4N}$.
There is a generalized genus character $\chi_{D}$ (see \cite[p.~508]{GKZ}) on the finite set $\Gamma\backslash\mathcal{Q}^\rho_{dD}$ which takes values in $\{0,1,-1\}$. 
For $Q=[Na,b,c]$ it is defined by
\begin{equation} \label{eq:chi-D-def}
  \chi_{D}(Q)=  \begin{cases}
      \left(\frac{D}{n}\right) & \text{ if }(a,b,c,D)=1,\\
      0 & \text{ otherwise},
  \end{cases}
\end{equation}
where $n$ is any integer coprime to $D$ represented by the form $aN_1x^2+bxy+cN_2y^2$ for some positive factorization $N=N_1N_2$ (the value $\left(\frac{D}{n}\right)$ is independent of the choice of $n$).

Our next result relates a product of half-integral weight coefficients to traces involving geometric invariants twisted by $\chi_D$.
When the discriminant $dD$ is negative, the twisted trace of a $\Gamma$-invariant function $f$ is defined as
\begin{equation} \label{eq:trace-def-intro-1}
    \Tr_{D, d}^{\rho}(f)
    =
    \sum_{Q\in\Gamma \backslash \mathcal{Q}^\rho_{dD}} \frac{\chi_{D}(Q)}{|\Gamma_{Q}|}f(z_{Q}),
\end{equation}
where $\Gamma_Q = \{\gamma \in \Gamma/\{\pm I\} : \gamma Q = Q\} \subseteq \Gamma/\{\pm I\}$.
When $dD$ is positive, there are two cases to consider depending on the sign of $D$.
We define
\begin{equation} \label{eq:trace-def-intro-2}
    \Tr_{D, d}^{\rho,\ep}(f)
    =
    \frac{1}{2\sqrt \pi}\sum_{Q\in\Gamma \backslash \mathcal{Q}^\rho_{dD}} \chi_{D}(Q) \times
    \begin{dcases}
    \int_{C_Q} f(z) \frac{|dz|}{y} & \text{ if } \ep D > 0, \\
    \int_{C_Q} i^{-1} \partial_z f(z) \, dz & \text{ if } \ep D < 0.
    \end{dcases}
\end{equation}
Note that $\partial_z f(z) \, dz$ is a $\Gamma$-invariant differential, so the latter integral is well-defined.
To unify the notation, we write $\Tr_{D,d}^{\rho,\ep}$ when $dD<0$ even though $\ep$ does not affect the definition in that case.
When $\ep = 1$ the definitions above closely resemble the traces appearing in \cite{DIT-Geom,ILT}, except that in \eqref{eq:trace-def-intro-1}--\eqref{eq:trace-def-intro-2} the sum is over the smaller set of quadratic forms having $b\equiv \rho \pmod{2N}$.
If $\rho\not\equiv-\rho\pmod{2N}$, then $\mathcal{Q}^{\rho}_{dD}$ does not contain both $Q=[a,b,c]$ and $Q'=[a,-b,c]$, so (1.6)--(1.7) are not forced by this symmetry to vanish when $f$ is odd. 
Define $\sigma\in \{0,1\}$ by $(-1)^\sigma = \ep$.

\begin{theorem} \label{thm:main-katok-sarnak}
    Suppose that $\varphi$ is a Hecke--Maass newform (see Section~\ref{Background}) on $\Gamma_0(N)$ with spectral parameter $r\neq 0$ satisfying $\varphi(-\bar z) = \ep \varphi(z)$.
    Let $\mu,\rho \in \Z/2N\Z$, and suppose that $d\equiv \mu^2 \pmod{4N}$ and $D \equiv \rho^2 \pmod{4N}$ are discriminants with $D$ fundamental.
    Let $\mathfrak D = \frac{\ep D}{4N}$ and $\mathfrak d = \frac{\ep d}{4N}$.
    Then
    \[
        \frac{i^\sigma|dD|^{\frac34}}{N}\sum_{\psi \in \mathcal B(\varphi)} \overline{b_{\rho}(\mathfrak D)} b_{\mu}(\mathfrak d)
        =
         \frac{\Tr_{D,d}^{\mu\rho,\ep}(\varphi)}{\langle \varphi,\varphi \rangle},
    \]
    where $\mathcal B(\varphi)$ is any orthonormal basis of the space of Maass cusp forms $\psi$ of weight $\frac12$, spectral parameter $\frac r2$, and type $\rho_L$, satisfying \[\Shim_D^{\rho} \psi = b_\rho(\mathfrak D) \varphi\]
    and chosen to consist of simultaneous eigenforms for $T_{p^2}$ with $p\nmid 2N$.
\end{theorem}

As a corollary to this Katok--Sarnak formula (in the case $d=D$), we obtain an analogue of the Kohnen--Zagier formula for vector-valued Maass forms (a similar formula appears in \cite{baruch-mao}).
If $\varphi$ is a Hecke--Maass newform on $\Gamma_0(N)$ with Fourier coefficients $a(n)$, and if $d$ is a fundamental discriminant, define
\[
    L(\varphi,d,s) = \sum_{n=1}^\infty \pfrac dn \frac{a(n)}{n^{s-\frac12}}
\]
for $\re s$ sufficiently large.
Then $L(\varphi,d,s)$ has an analytic continuation to all of $\C$.

\begin{theorem} \label{thm:main-kohnen-zagier} 
    Suppose that $\varphi$ is a Hecke--Maass newform on $\Gamma_0(N)$ with spectral parameter $r\neq 0$ satisfying $\varphi(-\bar z) = \ep \varphi(z)$.
    Suppose that $d$ is a fundamental discriminant coprime to $N$ and let $\mathfrak d = \frac{\ep d}{4N}$.
    Let $\rho \in \Z/2N\Z$ with $\rho^2 \equiv d\pmod{4N}$. 
    Then
    \begin{equation}
        2\pi|d|\sum_{\psi \in \mathcal B(\varphi)} |b_\rho(\mathfrak d)|^2 =  N \langle \varphi,\varphi \rangle^{-1} \left|\Gamma\left(\tfrac 12 - \tfrac{\ep \sgn d}{4} + \tfrac{ir}{2}\right)\right|^2 L(\varphi,d,\tfrac 12).
    \end{equation}
\end{theorem}

See Section~\ref{sec:atkin-lehner} for a generalization of Theorem~\ref{thm:main-kohnen-zagier} when $d$ and $N$ are not coprime.

We extend Theorem~\ref{thm:main-katok-sarnak} to Maass cusp forms of nonzero weights, as in \cite{ILT}, in Section~\ref{sec:higher-weights}.
For simplicity, we restrict to positive weights here.
The natural higher weight analogue of Theorem~\ref{thm:main-shimura} holds.
In the notation of Section~\ref{sec:higher-weights}, we have the following theorem.
Further details can be found in that section.

\begin{theorem} \label{thm:main-katok-sarnak-higher-weight}
    Suppose that $\varphi$ is a Hecke--Maass newform of even weight $k>0$ on $\Gamma_0(N)$ with spectral parameter $r\neq 0$ and with parity $\ep \in \{\pm 1\}$.
    Let $\mu,\rho \in \Z/2N\Z$, and suppose that $d\equiv \mu^2 \pmod{4N}$ and $D \equiv \rho^2 \pmod{4N}$ are discriminants with $D$ fundamental.
    Let $\mathfrak D = (-1)^{k/2}\frac{\ep D}{4N}, \mathfrak d =(-1)^{k/2} \frac{\ep d}{4N}$.
    Let $L$ denote the lattice $\Z$ with bilinear form $(x,y) = 2(-1)^{k/2}\ep Nxy$.
    Then
    \begin{equation}
    \langle \varphi,\varphi \rangle^{-1} \Tr_{D,d}^{\mu\rho,\ep}(\varphi) = B_k(r) |dD|^{\frac 34}\sum_{\psi\in \mathcal B(\varphi)} \overline{b}_{\rho}(\mathfrak D) b_\mu(\mathfrak d),
\end{equation}
where $\mathcal B(\varphi)$ is any orthonormal basis of the subspace of $\mathcal V_{(k+1)/2,r/2}(\rho_L)$ comprising Maass cusp forms $\psi$ satisfying $\Shim_D^{\rho} \psi = b_\rho(\mathfrak D) \varphi$ and chosen to consist of simultaneous eigenforms for $T_{p^2}$ with $p\nmid 2N$.
\end{theorem}

The trace $\Tr_{D,d}^{\mu\rho,\ep}$ is the weight $k$ analogue of \eqref{eq:trace-def-intro-1}--\eqref{eq:trace-def-intro-2} defined in Section~\ref{sec:9-residues}, $B_k(r)$ is an explicit constant given in Section~\ref{sec:9-kloo-zeta}, the parity of $\varphi$ is its eigenvalue under the involution described in Section~\ref{sec:9-residues}, and $\mathcal{V}_{(k+1)/2,r/2}(\rho_L)$ is the space of Maass cusp forms of weight $\frac{k+1}{2}$, spectral parameter $\frac r2$, and type $\rho_L$.

The proof of Theorem~\ref{thm:main-katok-sarnak} follows the approach of \cite{DIT-Geom,ILT}, computing the residues of traces of Poincar\'e series in two ways. 
In Section~\ref{sec:scalar} we recall some facts about Maass cusp forms of weight $0$ and introduce a modified Selberg Poincar\'e series $P_m^\varepsilon(z,s)$, whose residues involve only cusp forms of parity $\varepsilon$. 
In Section~\ref{sec:traces} we show that, up to a holomorphic function, the traces of $P_m^\varepsilon(z,s)$ are Dirichlet series formed from exponential sums over solutions to a quadratic congruence. 
In Section~\ref{sec:vector} we discuss vector-valued Maass forms, Hecke operators, and the Shimura lift, and we use an identity from \cite{AAW} to express these exponential sums in terms of Kloosterman sums for the Weil representation. 
The traces are therefore governed by Kloosterman zeta functions, whose residues we compute in Section~\ref{sec:spec} in terms of the coefficients of half-integral weight forms.
Comparing the two expressions for the residues in Section~\ref{sec:residues} yields Theorems~\ref{thm:main-shimura} and~\ref{thm:main-katok-sarnak}. 
In Section~\ref{sec:l-values} we specialize to $d=D$, where the cycle integrals become twisted $L$-values, and prove Theorem~\ref{thm:main-kohnen-zagier}. 
In Section~\ref{sec:atkin-lehner} we remove the assumption that $d$ and $N$ are coprime, and in Section~\ref{sec:higher-weights} we treat higher weights and prove Theorem~\ref{thm:main-katok-sarnak-higher-weight}.

\section{Scalar-valued Maass cusp forms} \label{sec:scalar}

\subsection{Background}\label{Background} An excellent reference for the material in this subsection is \cite[Sections~4 and 6]{DFI}.
The hyperbolic Laplacian is the differential operator
\[
    \Delta = y^2\left(\frac{\partial^2}{\partial x^2}+\frac{\partial^2}{\partial y^2}\right).
\]
Let $N$ be a positive integer.
A function $f$ is automorphic of level $N$ if 
\begin{equation}
    f(\gamma z) = f(z) \quad \text{for all } \gamma = \pmatrix abcd \in \Gamma_0(N).
\end{equation}
A Maass form is an automorphic function that grows at most polynomially at the cusps of $\Gamma_0(N)$ and that is also an eigenfunction of $\Delta$, i.e.
\[
    (\Delta + \lambda) f = 0.
\]
Such a function has a Fourier expansion at $\infty$ of the form
\begin{equation}
    f(z) = a_f(0)y^s + a'_f(0)y^{1-s} + \sum_{n\neq 0} a_f(n) W_{0,s-\frac 12}(4\pi |n|y) e(nx),
\end{equation}
where $\lambda = s(1-s)$ and $W_{\kappa,\mu}(y)$ denotes the $W$-Whittaker function \cite[\S 13.14]{NIST:DLMF}.
At each cusp of $\Gamma_0(N)$, the function $f$ has a Fourier expansion of a similar shape. 
If $a_f(0) = a_f'(0) = 0$, and if the corresponding statement holds at every other cusp, we say that $f$ is a Maass cusp form.

Let $\mathcal L(N)$ denote the Hilbert space of automorphic functions of level $N$ with respect to the Petersson inner product
\begin{equation}
    \langle f, g \rangle = \int_{\Gamma_0(N) \backslash \H} f(z) \overline{g(z)} \, \frac{dxdy}{y^2}.
\end{equation}
Then $\mathcal L(N)$ has an orthogonal decomposition
\[
    \mathcal L(N) = \mathcal E(N) \oplus \mathcal C(N),
\]
where $\mathcal E(N)$ is the Eisenstein subspace and $\mathcal C(N)$ is spanned by Maass cusp forms.
The operator $\Delta$ is defined on a dense subspace of $\mathcal L(N)$ and has a unique self-adjoint extension as an operator on $\mathcal L(N)$.
On the cuspidal subspace $\Delta$ has a pure point spectrum with finite multiplicity and infinitely many eigenvalues
\[
    0 < \lambda_1 \leq \lambda_2 \leq \cdots
\]
tending to infinity.
It is customary to write
\[
    \lambda = \tfrac 14 + r^2,
\]
where $r$ is called the spectral parameter.

Let $\mathcal U_{r}(N)$ denote the (finite dimensional) vector space of Maass cusp forms of level $N$ with spectral parameter $r$.
Since the level $N$ is fixed throughout the paper, we will write $\mathcal U_r$ instead.
On $\mathcal U_{r}$ there is an involution $X$ defined by $Xf(z) = f(-\bar z)$, and a function $f$ with $X$-eigenvalue $1$ (resp.~$-1$) is called even (resp.~odd).
Let $\mathcal U_{r}^\ep$ denote the eigenspace with respect to this involution corresponding to the eigenvalue $\ep = \pm 1$.
Coefficients of forms in this space satisfy $a(-n) = \ep a(n)$.

For each $n\geq 1$ the Hecke operator $T_n$ defined by
\begin{equation}
    (T_nf)(z) = n^{-1/2} \sum_{\substack{ad=n \\ (a,N)=1}} \sum_{b\bmod d} f\pfrac{az+b}{d}
\end{equation}
acts on $\mathcal U_{r}^\ep$.
When $n=p$ is prime and $p\nmid N$, we have
\begin{equation}
    T_p \sum_{n\neq 0} a(n) W_{0,ir}(4\pi |n|y) e(nx) = \sum_{n\neq 0} \left(p^{1/2}a(pn) + p^{-1/2} a(n/p)\right) W_{0,ir}(4\pi |n|y) e(nx).
\end{equation}
The Hecke operators commute with each other and with $X$, and for $(n,N)=1$ they are self-adjoint with respect to the Petersson inner product.
Thus we can choose an orthogonal basis for $\mathcal U_{r}$ which consists of common eigenfunctions of all $T_n$ with $(n,N)=1$.
These are called Hecke-Maass cusp forms.
There is also a theory of Hecke-Maass newforms \cite[\S8.5]{iwaniec} that completely parallels the usual Atkin-Lehner-Li theory in the holomorphic case \cite{AL,Li}.
The space $\mathcal U_r$ splits as $\mathcal U_r = \mathcal U_r^{\text{old}} \oplus \mathcal U_r^{\text{new}}$, and the new subspace $\mathcal U_r^{\text{new}}$ is spanned by eigenfunctions of all the Hecke operators.
Such an eigenfunction that is normalized with $a(1) = 1$ is called a newform.

Let $\mathcal H_{r}$ denote an orthogonal basis of Maass cusp forms (not necessarily Hecke eigenforms) for $\mathcal U_{r}$, and similarly $\mathcal H_r^\ep$ a basis for $\mathcal U_r^\ep$.
We write an element of $\mathcal H_{r}^\ep$ as
\begin{equation}
    \varphi(z) = \sum_{n\neq 0} a(n) W_{0,ir}(4\pi |n|y) e(nx) = 2\sum_{n=1}^\infty a(n) W_{0,ir}(4\pi ny) \cs(2\pi nx),
\end{equation}
where
\begin{equation} \label{eq:cs-def}
    \cs(x) = 
    \begin{cases}
        \cos x & \text{ if } \ep = 1, \\
        i\sin x & \text{ if } \ep = -1.
    \end{cases}
\end{equation}

\subsection{Poincar\'e series}
One of the clever ideas of \cite{ILT} is to use two types of Poincar\'e series which have complementary advantages and whose residues agree at the spectral points. 
The Niebur Poincar\'e series appear naturally in the spectral theory of the hyperbolic Laplacian, but they grow exponentially at the cusps of $\Gamma=\Gamma_0(N)$, while the Selberg Poincar\'e series, which are not eigenfunctions of the Laplacian, decay nicely at the cusps.

A Poincar\'e series of level $N$ is a series of the form
\begin{equation}
    \sum_{\gamma\in \Gamma_\infty \backslash \Gamma} \phi(\im \gamma z) e(m \re \gamma z),
\end{equation}
where $\Gamma_\infty = \{\pm \pmatrix 1n01 : n\in \Z\}$. 
For absolute convergence the bound $\phi(y) \ll y^{1+\delta}$ as $y\to 0^+$ for some $\delta>0$ is sufficient. 

For $m\neq 0$ the Niebur Poincar\'e series is the function
\begin{equation}
    F_m(z,s) = \frac{\Gamma(s)}{4\pi|m|\Gamma(2s)} \sum_{\gamma \in \Gamma_\infty \backslash \Gamma} M_{0,s-\frac 12}(4\pi|m| \im \gamma z) e(m \re \gamma z) ,
\end{equation}
where $M_{\kappa,\nu}(y)$ is the $M$-Whittaker function \cite[\S~13.4]{NIST:DLMF} and $\re(s) > 1$.
The function $F_m(z,s)$ is analytic as a function of $s$ in the region $\re(s) > 1$, and it appears as the $m$-th Fourier coefficient of the automorphic Green function $G(z,z',s)$ (see \cite[Theorem~3.1]{Fay}).
The function $G(z,z',s)$ has a meromorphic continuation with poles at the spectral points $\frac 12+ir$ corresponding to spectral parameters of Maass cusp forms.
Here, and throughout the residue calculations below, we assume that $r\in\mathbb R\setminus\{0\}$.
The following is Proposition~3 of \cite{DIT-Geom}.
We prove a similar result in the setting of vector-valued forms in \eqref{eq:residue-NP} below.

\begin{proposition} \label{prop:residue-NP}
The Poincar\'e series $F_m(z,s)$ has a meromorphic continuation to $\re s > 0$ with poles at the spectral points $\frac 12+ir$ for which $\mathcal U_r \neq \{0\}$, and with residues given by
\begin{equation}\label{eq:residue-NP-scalar}
    \Res_{s=\frac 12+ir} (2s-1) F_{m}(z,s) = \sum_{\varphi \in \mathcal H_{r}} \frac{\bar a(m)}{\langle \varphi, \varphi \rangle}\varphi(z).
\end{equation}
\end{proposition}

Again for $m \neq 0$, the Selberg Poincar\'e series\footnote{For positive $m$ see \cite{Selberg,ILT}, and for the extension to nonzero $m$ see \cite{yoshida}} for $\Gamma=\Gamma_{0}(N)$ is defined for $\re s >1$ by
\begin{equation}\label{Selberg}
P_{m}(z,s)=\sum_{\gamma\in\Gamma_{\infty}\backslash\Gamma} (\im \gamma z)^{s}e^{-2\pi |m| \im \gamma z}e(m \re \gamma z).
\end{equation}
This function is also analytic in $\re s > 1$ and has a meromorphic continuation to $\re s > 0$.

\begin{proposition} \label{prop:poincare-residue-0}
    The Poincar\'e series $P_m(z,s)$ has a meromorphic continuation to $\re s > 0$ with poles at the spectral points $\frac 12+ir$ for which $\mathcal U_r \neq \{0\}$, and with residues given by
\begin{equation}\label{residue-Pm}
    \Res_{s=\frac 12+ir} P_m(z,s) 
    = (4\pi|m|)^{\frac 12-ir} \frac{\Gamma(2ir)}{\Gamma(\frac 12+ir)} \sum_{\varphi \in \mathcal H_r} \frac{\bar a(m)}{\langle \varphi,\varphi \rangle} \varphi(z).
\end{equation}
\end{proposition}

\begin{proof}
We follow the proof of \cite[Proposition~2.6]{ILT}.
The Poincar\'e series built from the seed function
\begin{align}
     \phi_{s}(y)=(4\pi |m|y)^{s}e^{-2\pi |m|y} - M_{0,s-\frac{1}{2}}(4\pi |m|y)
     \label{seed-comb-poincare}
\end{align}
is analytic in $\re s > 0$ because $\phi_s(y) \ll y^{\re s+1}$ as $y\to 0^+$ (see \cite[(13.14.14)]{NIST:DLMF}).
Thus the function
\[
    P_{m}(z,s)-\frac{\Gamma(2s)(4\pi |m|)^{1-s}}{\Gamma(s)}F_{m}(z,s)
\]
has analytic continuation to $\re s > 0$.
It follows that $P_m$ has a meromorphic continuation to $\re s > 0$ with the same poles as $F_m$, and
\begin{align*}
    \Res_{s=\frac 12+ir}  P_m(z,s) 
    &= \frac{\Gamma(1+2ir)(4\pi|m|)^{\frac 12-ir}}{2ir\Gamma(\frac 12+ir)} \Res_{s=\frac 12+ir} (2s-1)F_m(z,s) \\
    &= (4\pi|m|)^{\frac 12-ir}\frac{\Gamma(2ir)}{\Gamma(\frac 12+ir)} \sum_{\varphi \in \mathcal H_r} \frac{\bar a(m)}{\langle \varphi,\varphi \rangle} \varphi(z)
\end{align*}
by Proposition~\ref{prop:residue-NP}.
\end{proof}

It will be convenient to work with a modified Selberg Poincar\'e series whose residues pick out only the even or odd Maass cusp forms.
Define $\sigma \in \{0,1\}$ by
\begin{equation} \label{eq:sigma-ep-relation}
    (-1)^\sigma = \ep.
\end{equation}
For $m > 0$ and $\ep=\pm 1$ define
\begin{equation}\label{modified-Selberg}
    P^{\ep}_m(z,s) = \tfrac 12 \left(i^{-\sigma}P_m(z,s) + i^{\sigma}P_{-m}(z,s)\right).
\end{equation}
Then the residue of $P_m^\ep (z,s)$ at $s=\frac 12+ir$ involves the coefficient
\[
    \tfrac 12 (a(m) + \ep a(-m)) = 
    \begin{cases}
        a(m) & \text{ if } \varphi \in \mathcal U_r^\ep, \\
        0 & \text{ otherwise}.
    \end{cases}
\]
Thus
\begin{equation} \label{eq:residue-modified-selberg-poincare}
    \Res_{s=\frac 12+ir} P_m^\ep(z,s) 
    = i^{-\sigma}(4\pi|m|)^{\frac 12-ir} \frac{\Gamma(2ir)}{\Gamma(\frac 12+ir)} \sum_{\varphi \in \mathcal H_r^\ep} \frac{\bar a(m)}{\langle \varphi,\varphi \rangle} \varphi(z).
\end{equation}

\section{Traces of Selberg Poincar\'e series}
\label{sec:traces}

Recall the assumptions from the introduction: $d$ and $D$ are discriminants with $D$ a fundamental discriminant, both $d$ and $D$ are squares modulo $4N$, and $\rho$ is a residue class modulo $2N$ with $dD\equiv \rho^2 \pmod{4N}$.
When $Q=[a,b,c]$ is a quadratic form we will write $\chi_D(Q)$ as $\chi_D(a,b,c)$.
For $m$ and $c$ nonzero integers, we set 
\begin{equation}\label{eq:tmddc-def}
T_{m}^\rho(d, D, c) = \sum_{\substack{b\bmod{2Nc}\\b\equiv \rho (2N)\\ b^2 \equiv dD (4Nc)}} \chi_{D}\left(Nc, b,\frac{b^2-dD}{4Nc}\right) e\left(-\frac{mb}{2Nc}\right).
\end{equation}
For fixed $d,D,N$, the quadratic congruence condition $b^2 \equiv dD\pmod{4Nc}$ has $\ll |c|^\epsilon$ solutions, from which it follows that
\begin{equation} \label{eq:T-m-upper-bound}
    T_{m}^\rho(d, D, c) \ll_{d,D,N} |c|^\epsilon.
\end{equation}
In this section we compute the traces of Selberg Poincar\'e series in terms of these sums.
Similar computations appear in \cite{DIT11,DIT-Geom,ILT}.

The following lemmas will be useful in this section.
Recall that $\Gamma=\Gamma_0(N)$ and let $\bar \Gamma = \Gamma_0(N) / \{\pm I\}$. We will write $\Gamma_\infty$ for both the subgroup of $\Gamma$ and its image in $\bar \Gamma$.
\begin{lemma}\label{bijection-double-cosets}
The map $\big([Q],\Gamma_{\infty}\gamma\Gamma_{Q}\big)\mapsto[\gamma Q]$
is a bijection
\[
\bigsqcup_{[Q]\in\bar\Gamma\backslash\mathcal Q_d^\rho}
\Gamma_\infty\backslash\bar\Gamma/\Gamma_Q
\longleftrightarrow
\Gamma_\infty\backslash\mathcal Q_d^\rho.
\]
\end{lemma}

\begin{lemma}\label{bijection-single-cosets}
For positive $d\neq\square$, the map $[a,b,c]\mapsto\big(a, b\bmod{2a}\big)$ is a bijection 
\[
    \Gamma_{\infty} \backslash \mathcal{Q}^\rho_{d} 
    \longleftrightarrow 
    \left\{(a,b):a\neq 0, \, N\vert a, \, b\bmod{2a}, \, b\equiv \rho(2N), \, b^2 \equiv d (4a) \right\}.
\]
For negative $d$, the bijection is the same, with the condition $a\neq 0$ replaced by $a>0$.
\end{lemma}

\begin{proposition} \label{prop:trace-of-selberg-poincare-1}
    Let $d,D$ be discriminants such that $dD\equiv \rho^2 \pmod{4N}$ and assume that $D$ is a fundamental discriminant. 
    If $dD<0$ then for $\re s > 1$ we have
    \begin{equation} \label{eq:trace-of-selberg-poincare-1}
        \sum_{Q\in \Gamma\backslash \mathcal Q^\rho_{dD}} \frac{\chi_D(Q)}{|\Gamma_Q|} P_m(z_Q,s) = \frac{|dD|^{\frac s2}}{(2N)^s} \sum_{c=1}^\infty \frac{T_m^\rho(d,D,c)}{c^s} + H_1(s),
    \end{equation}
    where $H_1(s)$ is a holomorphic function in the half-plane $\re s > 0$.
\end{proposition}

\begin{proof} From the definition \eqref{Selberg}, the left-hand side of \eqref{eq:trace-of-selberg-poincare-1} equals
\begin{multline*}
    \sum_{Q\in\Gamma\backslash\mathcal{Q}^\rho_{dD}}\frac{\chi_{D}(Q)}{|\Gamma_{Q}|}\sum_{\gamma\in\Gamma_{\infty}\backslash\Gamma} (\im \gamma z_{Q})^{s}e^{-2\pi |m|\im \gamma z_{Q}}e(m \re\gamma z_{Q}) \\
    =\sum_{Q\in\Gamma\backslash\mathcal{Q}^\rho_{dD}} \frac{\chi_{D}(Q)}{|\Gamma_{Q}|} \sum_{\gamma\in\Gamma_{\infty}\backslash\Gamma/\Gamma_{Q}}
 \sum_{\sigma\in\Gamma_{Q}}
(\im \gamma \sigma z_{Q})^{s}e^{-2\pi |m|\im \gamma \sigma z_{Q}}e(m \re\gamma \sigma z_{Q}).   
\end{multline*}
Because $\gamma z_{Q}=z_{\gamma Q}$ for $\gamma\in\Gamma$, and $\sigma Q=Q$ for $\sigma\in\Gamma_{Q}$, the latter expression equals
\begin{align} \label{eq:trace-1-with-gammas}
 \sum_{Q\in\Gamma\backslash\mathcal{Q}^\rho_{dD}}  \sum_{\gamma\in\Gamma_{\infty}\backslash\Gamma/\Gamma_{Q}}
 \chi_{D}(\gamma Q)
 (\im z_{\gamma Q})^{s}e^{-2\pi |m|\im z_{\gamma Q}}e(m \re z_{\gamma Q}).   
\end{align}
By Lemma~\ref{bijection-double-cosets} we can combine the sums into one sum over $\Gamma_\infty \backslash \mathcal Q^\rho_{dD}$.
Then Lemma~\ref{bijection-single-cosets} gives a parametrization of that set by pairs $(a,b)$ with
the corresponding $z_Q$ of the form
$z_{Q}=\frac{-b+i\sqrt{|dD|}}{2a}$.
Then \eqref{eq:trace-1-with-gammas} becomes
\begin{multline}
    \sum_{\substack{a\geq 1 \\ N\vert a}}
    \sum_{\substack{b\bmod 2a \\ b \equiv \rho (2N) \\ b^2 \equiv dD(4a)}}
    \chi_{D}\left(a, b,\frac{b^2-dD}{4a}\right)
    \left(\frac{\sqrt{|dD|}}{2a}\right)^{s}e\left(\frac{-mb}{2a}\right) e^{-2\pi|m|\frac{\sqrt{|dD|}}{2a}} \\
    =\frac{|dD|^{s/2}}{(2N)^s
    }\sum_{\substack{c\geq 1}}
    \frac{T_m^\rho(d,D,c)}{c^s} e^{-2\pi|m|\frac{\sqrt{|dD|}}{2Nc}},
\end{multline}
after replacing $a$ by $Nc$ and simplifying.
The Taylor series for the exponential function gives the first order approximation
\[
e^{-\frac{\pi |m|\sqrt{|dD|}}{Nc}}=1+\frac{g(c)}{c},
\]
where $g(c) \ll 1$ as $c\to \infty$.
This yields \eqref{eq:trace-of-selberg-poincare-1} with
\[
    H_1(s) = \frac{|dD|^{s/2}}{(2N)^s
    }\sum_{\substack{c\geq 1}}
    \frac{T_m^\rho(d,D,c)}{c^{s+1}} g(c),
\]
since by \eqref{eq:T-m-upper-bound}, $H_1(s)$ is analytic in $\re s > 0$.
\end{proof}

The next two cases involve sums of cycle integrals over $C_Q$, defined as follows (see \cite{shintani}).
If $Q=[a,b,c]$ with $a\neq 0$, let $S_Q$ denote the infinite geodesic connecting the two real roots of $Q(z,1)$, oriented counterclockwise if $a>0$, clockwise if $a<0$.
If $a=0$ (which occurs only when the discriminant is a perfect square), let $S_Q$ denote the vertical line connecting $-c/b$ and $\infty$, oriented upward if $b>0$ and downward if $b<0$. 
Let $\Gamma_Q\subseteq \bar\Gamma$ denote the stabilizer subgroup of $Q$.
If the discriminant of $Q$ is not a square, then $\Gamma_Q$ is an infinite cyclic group and $C_Q = \Gamma_Q\backslash S_Q$ is a geodesic of finite length.
Otherwise $\Gamma_Q$ is trivial and $C_Q=S_Q$ has infinite length.
For more information about these geometric invariants and their connection to quadratic fields, see \cite{DIT11,DIT-Geom}.

It will be helpful to parametrize $S_Q$ explicitly.
If $a \neq 0$ then one parametrization of $S_Q$ is given by
\begin{equation} \label{eq:param}
    z = \re z_Q + (\sgn a)e^{i(\sgn a)\theta} \im z_Q, \qquad 0\leq \theta \leq \pi,
\end{equation}
where $z_Q = -\frac{b}{2a}+i\frac{\sqrt{dD}}{2|a|}$ is the apex of the semicircle.
If $a=0$ then
\begin{equation} \label{eq:param-2}
    z = -\tfrac cb + it^{(\sgn b)}, \qquad 0 < t < \infty,
\end{equation}
parametrizes $S_Q$.
A calculation shows that on $S_Q$, the arc length measure $|dz|/y$ equals 
\[
    dz_Q = \frac{\sqrt{dD} \, dz}{Q(z,1)}.
\]
Indeed, when $a\neq 0$ both quantities equal $\frac{d\theta}{\sin\theta}$ using the parametrization \eqref{eq:param}, and when $a=0$ both quantities equal $\frac {dt}t$ using $\eqref{eq:param-2}$.

It will also be helpful to have an explicit description of quadratic forms with square discriminant.

\begin{lemma}\label{bijection-single-cosets-square} 
    For a positive integer $\ell$,
    the set $\{Q \in \mathcal{Q}^\rho_{\ell^{2}} : Q(1,0)=0\}$ is only nonempty if $\rho \equiv \pm \ell \pmod {2N}$.
    In that case, a complete set of representatives of the set $\{Q\in\Gamma_{\infty}\backslash\mathcal{Q}^\rho_{\ell^{2}} :Q(1,0)=0\}$ is
    \[
        \big\{ [0,\delta \ell,\mu] : \delta\in \{-1,1\}, \  \delta\ell \equiv \rho \pmod{2N}, \  0\leq \mu < \ell \big\}.
    \]
\end{lemma}

\begin{proposition} \label{prop:trace-of-selberg-poincare-2}
    Let $d,D$ be discriminants such that $dD\equiv \rho^2 \pmod{4N}$ and assume that $D$ is a fundamental discriminant. 
    If $dD>0$ then for $\re s > 1$ we have
    \begin{equation} \label{eq:trace-of-selberg-poincare-2}
        \sum_{Q\in \Gamma \backslash \mathcal Q^\rho_{dD}} \chi_D(Q) \int_{C_Q} P_m(z,s) \frac{|dz|}{y} = \sqrt\pi \frac{|dD|^{\frac s2}}{(2N)^s}  \frac{\Gamma(\frac s2)}{\Gamma(\frac{s+1}2)} 
        \sum_{c\neq 0} \frac{T_m^\rho(d,D,c)}{|c|^s} + H_2(s),
    \end{equation}
    where $H_2(s)$ is a holomorphic function in the half-plane $\re s > 0$.
\end{proposition}

\begin{proof}
Using the parametrizations \eqref{eq:param} and \eqref{eq:param-2}, we have
\begin{align}
    \sum_{Q\in \Gamma \backslash \mathcal Q^\rho_{dD}} &\chi_D(Q) \int_{C_Q} P_m(z,s) \frac{|dz|}{y}
    \\
    &=
    \sum_{Q\in\Gamma \backslash
    \mathcal{Q}^\rho_{dD}}
    \chi_{D}(Q)
    \sum_{\gamma\in\Gamma_{\infty} \backslash \Gamma/\Gamma_Q} 
    \sum_{\sigma\in \Gamma_Q} \int_{C_{Q}}(\im \gamma\sigma z )^{s}e^{-2\pi |m|\im \gamma \sigma z} e(m \re \gamma \sigma z) dz_Q \\
    &=
    \sum_{Q\in\Gamma \backslash
    \mathcal{Q}^\rho_{dD}}
    \chi_{D}(Q)
    \sum_{\gamma\in\Gamma_{\infty} \backslash \Gamma/\Gamma_Q} 
    \int_{S_{Q}}(\im \gamma z)^{s}e^{-2\pi |m|\im \gamma  z} e(m \re \gamma z) dz_Q. \label{eq:trace-2-with-gammas}
\end{align}
Next we make the change of variable $z\mapsto \gamma^{-1}z$.
This has the effect of replacing $dz_Q$ with $dz_{\gamma Q}$ and $S_Q$ with $S_{\gamma Q}$.
Thus, by Lemma~\ref{bijection-double-cosets}, the quantity \eqref{eq:trace-2-with-gammas} equals
\[
    \sum_{Q\in \Gamma_\infty \backslash \mathcal Q^\rho_{dD}} \chi_D(Q) \int_{S_Q} (\im z)^s e^{-2\pi|m|\im z} e(m\re z) \, dz_Q.
\]
We split the sum according to $a=0$ or $a\neq 0$, where $a=Q(1,0)$.
There are only quadratic forms with $a=0$ in the case that $dD$ is a square, say $dD=\ell^2$, with $D\mid \ell$, and then only if $\rho \equiv \pm \ell \pmod{2N}$.
Thus, by Lemmas~\ref{bijection-single-cosets} and \ref{bijection-single-cosets-square}, and the parametrizations \eqref{eq:param} and \eqref{eq:param-2}, we have
\begin{multline} \label{eq:trace-pos-pos-split}
    \sum_{Q\in \Gamma \backslash \mathcal Q^\rho_{dD}} \chi_D(Q) \int_{C_Q} P_m(z,s) \frac{|dz|}{y} = \sum_{\substack{a \neq 0 \\ N\mid a}} \sum_{\substack{b\bmod 2a \\ b\equiv \rho (2N) \\ b^2 \equiv dD (4a)}} \chi_D\left(a,b,\frac{b^2-dD}{4a}\right) e\pfrac{-mb}{2a} I\pfrac{\sqrt {dD}}{2|a|} \\
    + \sum_{\substack{\delta = \pm 1 \\ \delta\ell \equiv \rho(2N)}} \sum_{0 \leq \mu < \ell} \chi_D(0,\delta \ell,\mu) e\pfrac{-\delta m\mu}{\ell} \int_0^\infty t^{s-1} e^{-2\pi |m| t} dt,
\end{multline}
where the second term only appears if $dD=\ell^2$, and
\[
    I(\alpha) = \alpha^s \int_0^{\pi} (\sin \theta)^s e^{-2\pi \alpha |m|\sin \theta} e((\sgn a)\alpha m\cos \theta) \, \frac{d\theta}{\sin\theta}.
\]
The integral in \eqref{eq:trace-pos-pos-split} equals $(2\pi|m|)^{-s}\Gamma(s)$, so the corresponding term is analytic in $\re s > 0$. 

We approximate the integral $I(\alpha)$ using the Taylor series of $e^z$.
We have
\[
    e^{-2\pi \alpha|m|\sin \theta}e((\sgn a)\alpha m \cos \theta) = 1 + \alpha g(\theta),
\]
where $g(\theta) \ll 1$, uniformly for $\theta \in [0,\pi]$.
Since
\[
    \int_0^\pi (\sin \theta)^{s-1} \, d\theta = \frac{\sqrt\pi \, \Gamma(\frac s2)}{\Gamma(\frac{s+1}{2})},
\]
we have
\begin{align}
    I(\alpha) = \alpha^s \frac{\sqrt\pi \Gamma(\frac s2)}{\Gamma(\frac{s+1}{2})}
    + \alpha^{s+1} \int_0^{\pi} (\sin \theta)^{s-1} g(\theta) \, d\theta.
\end{align}
After replacing $a$ by $Nc$ in \eqref{eq:trace-pos-pos-split} we conclude that
\begin{equation}
    \sum_{Q\in \Gamma \backslash \mathcal Q^\rho_{dD}} \chi_D(Q) \int_{C_Q} P_m(z,s) \frac{|dz|}{y} =
    2^{-s}N^{-s}\sqrt \pi \, (dD)^{\frac s2} \frac{\Gamma(\frac s2)}{\Gamma(\frac{s+1}{2})} \sum_{c \neq 0} \frac{T_m^\rho(d,D,c)}{|c|^s} + H_2(s),
\end{equation}
where
\begin{multline}
    H_2(s) = 2^{-s-1}N^{-s-1} (dD)^{\frac{s+1}2} \sum_{c \neq 0} \frac{T_m^\rho(d,D,c)}{|c|^{s+1}} \int_0^\pi (\sin \theta)^{s-1} g(\theta) \, d\theta \\ + (2\pi|m|)^{-s} \Gamma(s) \sum_{\substack{\delta = \pm 1 \\ \delta\ell \equiv \rho(2N)}} \sum_{0 \leq \mu < \ell} \chi_D(0,\delta \ell,\mu) e\pfrac{-\delta m\mu}{\ell},
\end{multline}
(again, the second term only appears if $dD=\ell^2$)
which is analytic in $\re s > 0$.
\end{proof}

\begin{proposition} \label{prop:trace-of-selberg-poincare-3}
    Let $d,D$ be discriminants such that $dD\equiv \rho^2 \pmod{4N}$ and assume that $D$ is a fundamental discriminant. 
    If $dD>0$ then for $\re s > 1$ we have
    \begin{equation} \label{eq:trace-of-selberg-poincare-3}
        \sum_{Q\in \Gamma\backslash \mathcal Q^\rho_{dD}} \chi_D(Q) \int_{C_Q} \partial_z P_m(z,s) \, dz =  \sqrt\pi i\frac{|dD|^{\frac s2}}{(2N)^s} \frac{\Gamma(\frac{s+1}{2})}{\Gamma(\frac s2)} \sum_{c\neq 0} \frac{(\sgn c)T_m^\rho(d,D,c)}{|c|^s} + H_3(s),
    \end{equation}
    where $H_3(s)$ is a holomorphic function in the half-plane $\re s > 0$.
\end{proposition}

\begin{proof}
Let $f(z) = y^s e^{-2\pi |m| y} e(mx)$ so that $P_m(z,s) = \sum_{\gamma} f(\gamma z)$. Then
\[
    \partial_z P_m(z,s) = \sum_{\gamma \in \Gamma_\infty \backslash \Gamma} f'(\gamma z) \frac{d(\gamma z)}{dz},
\]
where $f' = \partial_z f = \frac 12(\frac{\partial f}{\partial x} - i \frac{\partial f}{\partial y})$.
Thus the left-hand side of \eqref{eq:trace-of-selberg-poincare-3} equals
\[
    \sum_{Q\in \Gamma \backslash \mathcal Q^\rho_{dD}} \chi_D(Q) \sum_{\gamma \in \Gamma_\infty \backslash \Gamma} \int_{C_Q} f'(\gamma z) \, d(\gamma z) =
    \sum_{Q\in \Gamma_\infty \backslash \mathcal Q^\rho_{dD}} \chi_D(Q) \int_{S_Q} f'(z) \, dz.
\]
Observe that
\[
    f'(z) = \pi i\left( m + |m| - \frac s{2\pi y} \right)f(z).
\]
The main term in \eqref{eq:trace-of-selberg-poincare-3} comes from the integral of $-is f(z) / 2 y$, summed over quadratic forms with $a=Q(1,0) \neq 0$.
This contribution equals
\[
    \frac 12\sum_{\substack{a \neq 0 \\ N\mid a}} \sum_{\substack{b \bmod 2a \\ b \equiv \rho(2N) \\ b^2 \equiv dD (4a)}} \chi_D\left(a,b,\frac{b^2-dD}{4a}\right) e\pfrac{-mb}{2a} I_a\left( \frac{\sqrt{dD}}{2|a|} \right),
\]
where (by \eqref{eq:param})
\[
    I_a(\alpha) = s\alpha^s \int_0^\pi (\sin \theta)^{s-1} e^{-2\pi|m|\alpha \sin \theta} e((\sgn a)\alpha m \cos \theta) e^{i(\sgn a)\theta} \, d\theta.
\]
We again approximate the exponential terms depending on $\alpha$ using the Taylor expansion and obtain
\[
    I_a(\alpha) = 2 \sqrt\pi i(\sgn a)\alpha^s \frac{\Gamma(\frac{s+1}2)}{\Gamma(\frac s2)} + \alpha^{s+1} h(\alpha),
\]
by \cite[(5.12.6) and (5.5.5)]{NIST:DLMF}, where $h(\alpha) \ll 1$.
Following an argument very similar to the one in the previous case, the remaining terms, including those corresponding to quadratic forms with $Q(1,0)=0$, sum to a function that is holomorphic in $\re(s) > 0$.
The result follows.
\end{proof}

For traces of the modified Selberg Poincar\'e series \eqref{modified-Selberg} these three propositions have a uniform description.
Recall that $\ep$ and $\sigma$ are related by \eqref{eq:sigma-ep-relation}.

\begin{proposition} \label{thm:traces-modified-selberg}
    Let $d,D$ be discriminants such that $dD\equiv \rho^2 \pmod{4N}$ and assume that $D$ is a fundamental discriminant. 
    If $dD$ is positive, define $\omega\in \{0,1\}$ by $(-1)^\omega = \ep \sgn D$.
    Then for $\re s > 1$ we have
    \begin{equation}
        \Tr_{D,d}^{\rho,\ep}(P_m^\ep(\cdot,s)) = C(s) \sum_{c = 1}^\infty \frac{\re (i^{-\sigma} T_m^\rho(d,D,c))}{c^s} + H(s),
    \end{equation}
    where
    \begin{equation} \label{eq:C(s)}
        C(s) = \frac{|dD|^{\frac s2}}{(2N)^s} \times
        \begin{dcases}
            1 & \text{ if } dD<0, \\
            \frac{\Gamma(\frac{s}{2}+\frac{\omega}{2})}{\Gamma(\frac{s}{2}+\frac{1-\omega}{2})} & \text{ if } dD>0,
        \end{dcases}
    \end{equation}
    and $H(s)$ is analytic in $\re s > 0$.
\end{proposition}

\begin{proof}
    In all three cases we use the property
    \[
        T_{-m}^\rho(d,D,c) = \overline{T_m^\rho(d,D,c)},
    \]
    which follows immediately from the definition \eqref{eq:tmddc-def}.
    This is enough to prove the formula in the case $dD<0$ because
    \[
        i^{-\sigma}T_{m}^\rho(d,D,c) + i^{\sigma}T_{-m}^\rho(d,D,c) = 2\re(i^{-\sigma}T_{m}^\rho(d,D,c)).
    \]

    Now suppose that $dD>0$.
    Since $\chi_D(-a,b,-c) = \sgn(D) \chi_D(a,b,c)$ we have
    \[
        T_m^\rho(d,D,-c) = \sgn(D) T_{-m}^\rho(d,D,c) = \sgn(D) \overline{T_{m}^\rho(d,D,c)}.
    \]
    For brevity, let $t_m(c) = T_m^\rho(d,D,c)$.
    Observe that $(-1)^\omega \sgn D = (-1)^\sigma$, so
    \begin{align}
        \sum_{c\neq 0} |c|^{-s} & (\sgn c)^\omega (i^{-\sigma} t_m(c) + i^\sigma t_{-m}(c)) \\
        &= \sum_{c>0} |c|^{-s}\left(i^{-\sigma}t_m(c) +i^{\sigma}t_{-m}(c) + (-1)^\omega i^{-\sigma}t_m(-c) + (-1)^\omega i^{\sigma}t_{-m}(-c) \vphantom{\overline{t_{m}(c)}}\right) \\
        &= \sum_{c>0} |c|^{-s} \left(i^{-\sigma}t_m(c) +  i^{\sigma} \overline{t_{m}(c)} + (-1)^\sigma i^{-\sigma} \overline{t_m(c)} + (-1)^\sigma i^{\sigma}t_{m}(c) \right) \\
        &= 4 \sum_{c>0} |c|^{-s} \re(i^{-\sigma}t_m(c)).
    \end{align}
    This completes the proof.
\end{proof}

\section{Vector-valued Maass cusp forms}
\label{sec:vector}

We fix an even lattice $L$ with bilinear form $(\cdot,\cdot)$ and signature $(b^+,b^-)$.
Let $q(x)=\frac 12(x,x)$ denote the associated (integer-valued) quadratic form.
The dual lattice is given by
\[
	L'=\{ x\in L\otimes \Q : (x,y) \in \Z \text{ for all }y\in L \},
\]
and the quotient $L'/L$ is a finite abelian group called the discriminant group.
Let $\{\e_\gamma : \gamma\in L'/L\}$ denote the standard basis of the vector space $\C[L'/L]$.

The Weil representation is a unitary representation
\[
	\rho_L : \Mp_2(\Z) \to \operatorname{GL}(\C[L'/L]).
\]
On the generators $T=(\pmatrix 1101,1)$ and $S=(\pmatrix{0}{-1}{1}{0},\sqrt z)$ of $\Mp_2(\Z)$ it is given explicitly by
\begin{align}
	\rho_L(T) \e_\gamma &= e(q(\gamma)) \e_\gamma, \label{eq:rho-T-transform} \\
	\rho_L(S) \e_\gamma &= \frac{i^{(b^--b^+)/2}}{\sqrt{|L'/L|}} \sum_{\delta\in L'/L} e(-(\gamma,\delta)) \e_\delta.
\end{align}
The center of $\Mp_2(\Z)$ is generated by $Z=S^2=(\pmatrix{-1}{0}{0}{-1},i)$, and
\begin{equation} \label{eq:rho-Z}
    \rho_L(Z)\e_\gamma = i^{b^--b^+} \e_{-\gamma}.
\end{equation}
If we order the elements of $L'/L$, we may identify $\rho_L(\mathfrak g)$ with a matrix and $\e_\gamma$ with an elementary column vector.
Then
\begin{equation}\label{eq:rho-L-unitary}
    \rho_L(\mathfrak g)\overline{\rho_L(\mathfrak g)}^T = 1.
\end{equation}

For a vector-valued function $f:\H\to \C[L'/L]$, we write
\begin{equation}
	f = \sum_{\gamma\in L'/L} f_\gamma \e_\gamma
\end{equation}
so each component $f_\gamma$ is a scalar-valued function $f_\gamma : \H\to \C$.
For $\mathfrak g=(M,\phi)\in \Mp_2(\Z)$ we define the weight $k$ slash operator by
\[
	(f\sl_k \mathfrak g)(z) = \pfrac{\phi(z)}{|\phi(z)|}^{-2k} \rho_L(\mathfrak g)^{-1} f(Mz).
\]
Throughout, we will assume that $k\in \frac 12 \Z$.
A vector-valued function $f$ is automorphic of weight $k$ and type $\rho_L$ if
\begin{equation}
	f\sl_k \mathfrak g = f \quad \text{ for all } \mathfrak g \in \Mp_2(\Z).
\end{equation}
Such a function needs to satisfy $f = f\sl_k Z^2 = (-1)^{-2k-b^-+b^+}f$, so if $f$ is nonzero then
\begin{equation} \label{eq:sigma-def}
    \sigma := k+\tfrac 12(b^--b^+) \in \Z.
\end{equation}
In this case we have $f_\gamma = (-1)^\sigma f_{-\gamma}$.
If $f$ and $g$ are automorphic of weight $k$, their inner product is given by
\[
    \langle f, g \rangle = \int_{\SL_2(\Z) \backslash \mathbb H} \sum_{\gamma\in L'/L} f_\gamma(z) \overline{g_\gamma(z)} \, \frac{dxdy}{y^2}. 
\]
The hyperbolic Laplacian 
\begin{equation}
	\Delta_k = y^2\left(\frac{\partial^2}{\partial x^2}+\frac{\partial^2}{\partial y^2}\right) - iky \frac{\partial}{\partial x}
\end{equation}
acts on vector-valued functions componentwise.
We say that $f$ is a weight $k$ Maass form of type $\rho_L$ if
\begin{enumerate}
    \item $f$ is automorphic of weight $k$ and type $\rho_L$,
    \item $f$ is an eigenform of $\Delta_k$ with eigenvalue $\lambda_f$, i.e.~$(\Delta_k + \lambda_f)f = 0$, and
    \item there exists a $\delta > 0$ such that each component $f_\gamma$ of $f$ satisfies
    \begin{equation}
	f_\gamma(z) \ll_\gamma y^{\delta} \text{ as }y \to \infty.
    \end{equation}
\end{enumerate}
Let $\mathcal A_{k,r}(\rho_L)$ denote the vector space of Maass forms of weight $k$ and type $\rho_L$ with eigenvalue 
\[
    \lambda=\tfrac 14+r^2.
\]
If $r\neq 0$, each $f$ in $\mathcal A_{k,r}(\rho_L)$ has a Fourier expansion of the form
\begin{equation} \label{eq:Maass-form-Fourier-exp}
	f(z) = \sum_{\substack{\gamma\in L'/L \\ q(\gamma)\in \Z}} \left(c_\gamma(0)y^{\frac 12+ir} + c_\gamma'(0)y^{\frac 12-ir}\right)\e_\gamma + \sum_{\gamma\in L'/L} \sum_{\substack{\mathfrak n\in \Z+q(\gamma) \\ \mathfrak n\neq 0}} c_\gamma(\mathfrak n) W_{\frac k2\sgn(\mathfrak n),ir} (4\pi |\mathfrak n|y) e(\mathfrak nx) \e_\gamma,
\end{equation}
where the coefficients $c_\gamma(\mathfrak n)$ for $\mathfrak n\neq 0$ are computed by
\begin{equation} \label{eq:Fourier-exp-coeffs}
    c_\gamma(\mathfrak n) W_{\frac k2\sgn(\mathfrak n), ir}(4\pi|\mathfrak n|y) = \int_0^1 f(z)^T \e_\gamma e(-\mathfrak nx) \, dx.
\end{equation}
If $c_\gamma(0)=c_\gamma'(0)=0$ for all $\gamma$ then $f$ is called a cusp form.
We denote the subspace of weight $k$ Maass cusp forms with spectral parameter $r$ by $\mathcal V_{k,r}(\rho_L)$, and we fix an orthonormal basis $\mathcal B_{k,r}(\rho_L)$.
Throughout this paper $\psi$ will denote an element of $\mathcal B_{k,r}(\rho_L)$, i.e.~a spectrally normalized ($\lVert \psi \rVert = 1$) cusp form with Fourier coefficients $b_\gamma(\mathfrak n)$, that is,
\begin{equation} \label{eq:psi-fourier-exp}
    \psi(z) = \sum_{\gamma\in L'/L} \sum_{\substack{\mathfrak n\in \Z+q(\gamma) \\ \mathfrak n\neq 0}} b_\gamma(\mathfrak n) W_{\frac k2\sgn(\mathfrak n),ir} (4\pi |\mathfrak n|y) e(\mathfrak nx) \e_\gamma.
\end{equation}

For the remainder of this section, we focus on the special case when $L$ is a rank one lattice and $k\in \frac 12\Z \setminus \Z$.
Without loss of generality we may take 
\begin{equation} \label{eq:rank-one-lattice}
    L=\Z \quad \text{ and } \quad (x,y) = 2\ep Nxy,
\end{equation} 
where $\ep=\pm 1$.
This $\ep$ is related to $\sigma$ in \eqref{eq:sigma-def} by $\ep(-1)^{k-1/2} = (-1)^\sigma$.
In particular, when $k=\frac 12$, $(-1)^\sigma = \ep$.
This is the lattice from the introduction and $L'/L \cong \Z/2N\Z$.
For $\mu \in \Z/2N\Z$ we will write the standard basis element $\e_{\frac\mu{2N}}$ as $\e_\mu$ for brevity, so the Fourier expansion is written as
\begin{equation} \label{eq:psi-fourier-exp-rank-1}
    \psi(z) = \sum_{\mu\bmod 2N} \sum_{\substack{\mathfrak n\in \Z+q(\tilde\mu) \\ \mathfrak n\neq 0}} b_\mu(\mathfrak n) W_{\frac k2\sgn(\mathfrak n),ir} (4\pi |\mathfrak n|y) e(\mathfrak nx) \e_\mu,
\end{equation}
where $\tilde \mu = \frac{\mu}{2N}$.

\subsection{Hecke operators}
Bruinier and Stein \cite{bruinier-stein}, and later Stein \cite{stein} defined Hecke operators $T_{p^2}$ acting on spaces of modular forms with the Weil representation.
An alternative construction of Hecke operators $\mathcal H_{p^2}$ is given in \cite{BCJ}, where it is also shown that the operators $T_{p^2}$ and $\mathcal H_{p^2}$ coincide (though this is not at all obvious).
Since both of these constructions only depend on the slash action and the Weil representation, it is easy to extend their definitions to spaces of Maass forms.
In \cite{bruinier-stein} it is shown that the Hecke operators commute with each other and are self-adjoint with respect to the Petersson inner product.

Theorem~4.10 of \cite{bruinier-stein} gives a formula for the action of $T_{p^2}$ when $p\nmid 2N$.
Each of the matrices appearing in the definition of $T_{p^2}$ in that paper have determinant $p^2$, so the necessary modification for Maass forms is simply to multiply their formula by $p^{-k}$ to account for the difference between the holomorphic and nonholomorphic slash operators.
We follow the normalization in \cite{ks} by multiplying by an extra factor of $p$.
This leads to the following proposition for the effect of $T_{p^2}$ on Fourier expansions (see also Remark~4.11 of \cite{bruinier-stein}).

\begin{proposition}\label{prop:hecke}
    Suppose that $L$ is the lattice \eqref{eq:rank-one-lattice}. Let $\psi \in \mathcal V_{k,r}(\rho_L)$ have Fourier expansion \eqref{eq:psi-fourier-exp-rank-1}. If $p\nmid 2N$ then
    \begin{equation}
        (T_{p^2}\psi)(z) = \sum_{\mu\bmod 2N} \sum_{\substack{\mathfrak n\in \Z+q(\tilde \mu) \\ \mathfrak n\neq 0}} c_\mu(\mathfrak n) W_{\frac k2\sgn(\mathfrak n), ir}(4\pi|\mathfrak n|y) e(\mathfrak nx) \e_\mu,
    \end{equation}
    where
    \begin{equation}
        c_\mu(\mathfrak n) = p b_{p\mu}(p^2 \mathfrak n) + p^{-\frac 12}  \pfrac {n}p b_\mu(\mathfrak n) + p^{-1}b_{\mu/p}(\mathfrak n/p^2)
    \end{equation}
    and $n=4\ep N \mathfrak n\in \Z$.
    The third term only appears if $\operatorname{ord}_p(\mathfrak n) \geq 2$.
\end{proposition}

\subsection{The Shimura lift}
As in the case of holomorphic forms, there is a Shimura lift that maps cusp forms of half-integer weight to cusp forms of integer weight.
Here we define a Shimura lift on the space $\mathcal V_{\frac 12,r}(\rho_L)$, again in the special case of the rank one lattice \eqref{eq:rank-one-lattice}.
Recall that $\sigma \in \{0,1\}$ satisfies $\ep = (-1)^\sigma$.

Let $\psi\in\mathcal{V}_{\frac 12, r}(\rho_{L})$ have Fourier expansion \eqref{eq:psi-fourier-exp}
and let $D$ be a fundamental discriminant. 
Let $\rho\pmod{2N}$ be such that $D\equiv\rho^{2}\pmod{4N}$ and let $\mathfrak D = \frac{\ep D}{4N}$.
Then define the Shimura lift of $\psi$ as
\[
{\rm Shim}_{D}^\rho\psi(z) = 2\sum_{n = 1}^\infty a_{D}(n)W_{0,2ir} (4\pi ny) \times 
\begin{cases}
    \cos(2\pi n x) & \text{ if } \ep = 1, \\
    i\sin(2\pi n x) & \text{ if } \ep = -1,
\end{cases}
\]
where
\begin{equation}\label{Shimura-Fourier-Coeff-def-2}
   a_{D}(n) = \sqrt{n}\sum_{u\mid n}\left(\frac{D}{u}\right) u^{-\frac32}
b_{\rho\frac{n}{u}}\left(\mathfrak D\frac{n^2}{u^2}\right).  
\end{equation}
We will prove in Section~\ref{sec:residues} that $\Shim_D^\rho \psi$ is a Maass cusp form of weight $0$ with Laplace eigenvalue $\frac 14+(2r)^2$.
Here we prove that the Shimura lift is Hecke-equivariant.
\begin{proposition} \label{prop:shim-hecke-equivariant}
Let $\psi\in\mathcal{V}_{\frac 12, r}(\rho_{L})$ and let $D$ be a fundamental discriminant. Then for each $p\nmid 2N$ we have
   \begin{equation}\label{Hecke-Shimura-commute-thm}
     T_{p}\Shim_D^\rho\psi = \Shim_D^\rho  T_{p^2}\psi.  
   \end{equation}
\end{proposition}
\begin{proof}
To simplify notation, write
\[
    B(n) = b_{\rho n}\left(\mathfrak D n^2\right),
\]
with the convention that $B(n) = 0$ if $n\notin \Z$.
The $n$-th Fourier coefficient on the left-hand side of \eqref{Hecke-Shimura-commute-thm} is
 \begin{multline} \label{eq:hecke-shim-1}
    p^{1/2}a_{D}(pn) + p^{-1/2}a_{D}(n/p) \\
    = pn^{\frac 12} \sum_{u\mid pn} \pfrac Du u^{-\frac 32} B\pfrac {pn}u + p^{-1} n^{\frac 12} \sum_{u \mid n/p} \pfrac Du u^{-\frac 32} B\pfrac{n}{pu},
 \end{multline}
where the second term only appears if $p\mid n$.
In the notation of Proposition~\ref{prop:hecke}, the $n$-th coefficient on the right-hand side of \eqref{Hecke-Shimura-commute-thm} is
 \begin{multline} \label{eq:hecke-shim-2}
 n^{1/2}\sum_{u\mid n}\left(\frac{D}{u}\right)u^{-\frac 32}
c_{\rho\frac{n}{u}}\left(\mathfrak D\frac{n^2}{u^2}\right)
=  
pn^{\frac 12} \sum_{u\mid n}\left(\frac{D}{u}\right) u^{-\frac 32} B\pfrac{pn}u 
\\
+p^{-\frac 12}n^{\frac 12} \sum_{u\mid n}\left(\frac{D}{u}\right)u^{-\frac 32} \left(\frac{D\frac{n^2}{u^2}}{p}\right) B\pfrac nu
+ p^{-1}n^{\frac12}\sum_{u\mid n}\left(\frac{D}{u}\right)u^{-\frac 32}
B\pfrac n{pu},
 \end{multline}
where each $B(n/pu)$ term only appears if $\operatorname{ord}_p(Dn^2/u^2)\geq 2$.
Since $D$ is a fundamental discriminant, $\operatorname{ord}_p(D)\leq 1$, so $\operatorname{ord}_p(Dn^2/u^2)\geq 2$ implies that $pu\mid n$ (and this agrees with the convention $B(n/pu) = 0$ if $n/pu\notin \Z$).
Thus the condition $u\mid n$ in the last sum in \eqref{eq:hecke-shim-2} can be written $u\mid n/p$, i.e.~that sum exactly matches the last sum in \eqref{eq:hecke-shim-1}.

By the previous discussion, it suffices to prove that
\begin{multline}\label{hecke-shim-first-identity}
    pn^{\frac 12} \sum_{u\mid pn} \pfrac Du u^{-\frac 32} B\pfrac {pn}u \\
    = pn^{\frac 12} \sum_{u\mid n}\left(\frac{D}{u}\right) u^{-\frac 32} B\pfrac{pn}u + p^{-\frac 12}n^{\frac 12} \sum_{u\mid n}\left(\frac{D}{u}\right)u^{-\frac 32} \left(\frac{D\frac{n^2}{u^2}}{p}\right) B\pfrac nu.
\end{multline}
We split the sum on the left-hand side according to whether or not $p\mid \frac{pn}{u}$.
Since the condition $u\mid n$ is equivalent to the joint condition $u\mid pn$ and $p\mid \frac{pn}u$, \eqref{hecke-shim-first-identity} will follow if we can prove that
\[
    pn^{\frac 12} \sum_{\substack{u\mid pn \\ p\nmid pn/u}} \pfrac Du u^{-\frac 32} B\pfrac {pn}u = p^{-\frac 12}n^{\frac 12} \left(\frac{D}{p}\right) \sum_{\substack{u\mid n \\ p\nmid n/u}}\left(\frac{D}{u}\right)u^{-\frac 32} B\pfrac nu.
\]
If $u\mid pn$ and $p\nmid pn/u$ then $u$ is of the form $u=pa$ with $a\mid n$ and $p\nmid n/a$, and thus the above equation is true.
\end{proof}

\subsection{Kloosterman sums}
For $\alpha,\beta\in L'/L$, let $\rho_{\alpha\beta}(\mathfrak g)$ denote the entry in $\rho_L(\mathfrak g)$ given by
\[
    \rho_{\alpha\beta}(\mathfrak g) = \e_\alpha^T \rho_L(\mathfrak g) \e_\beta.
\]
A formula for $\rho_{\alpha\beta}(\mathfrak g)$, due to Shintani, is given in \cite[Proposition~1.1]{Bruinier}.
One consequence of that formula is the relation
\begin{equation} \label{eq:rho-neg-a-d}
    \bar\rho_{-\alpha\beta}\pmatrix abcd = i^{b^+-b^-}\rho_{\alpha\beta}\pmatrix{-a}bc{-d}.
\end{equation}
For $c\neq 0$ and $m\in \Z+q(\alpha)$ and $n\in \Z+q(\beta)$, the Kloosterman sum is given by
\begin{equation} \label{eq:S-alpha-beta-def}
	S_{\alpha,\beta}(m,n,c) = e^{-\pi i \sgn(c) k/2} \sum_{\substack{d\bmod c \\ (c,d)=1}} \bar\rho_{\alpha\beta} \pMatrix abcd e\pfrac{ma+nd}{c},
\end{equation}
where $\pmatrix abcd$ is any matrix in $\SL_2(\Z)$ with bottom row $(c,d)$,
and it satisfies
\begin{equation} \label{eq:kloo-neg-s-conjugate}
    S_{\alpha,\beta}(m,n,c) = \overline{S_{\alpha,\beta}(m,n,-c)}.
\end{equation}

When $L$ is the rank one lattice in \eqref{eq:rank-one-lattice}, we assume that $k=\frac 12$ and write $S_{\rho,\mu}^\ep(m,n,c)$ to emphasize the sign of the bilinear form and to match the convention of writing $\e_\mu$ when $\mu \in \Z/2N\Z$.
In \cite{AAW}, Anderson, Woodall, and the first author proved that these Kloosterman sums are related to the sums $T_m^\rho(d,D,c)$ from the previous section.

\begin{proposition} \label{prop:TeqS}
    Suppose $L$ is the lattice in \eqref{eq:rank-one-lattice} and define $\sigma \in \{0,1\}$ by $\ep = (-1)^\sigma$.
    Let $d,D$ be discriminants with $D$ fundamental and assume that $d\equiv \mu^2 \pmod{4N}$ and $D \equiv \rho^2 \pmod{4N}$ for some $\mu,\rho \in \Z/2N\Z$.
    Let $\mathfrak D = \frac{\ep D}{4N}$ and $\mathfrak d = \frac{\ep d}{4N}$.
    Then for $c \geq 1$ we have
    \begin{equation}
        i^{-\sigma}T_m^{\mu\rho}(d,D,c) = \sqrt{2N} \sum_{u\mid (m,c)}\pfrac Du
        \sqrt{\frac u{c}} \, S_{-\ep\rho \frac mu,\mu}^\ep\left(\mathfrak D\frac{m^2}{u^2},\mathfrak d,\frac cu \right).
    \end{equation}
\end{proposition}

This proposition and Proposition~\ref{thm:traces-modified-selberg} together show that the traces of the modified Selberg Poincar\'e series $P_m^\ep(z,s)$ are related to the Kloosterman zeta function
\begin{equation}
    Z_{\rho,\mu}^\ep(\mathfrak m,\mathfrak n,s) = \frac 12\sum_{c\neq 0} \frac{S_{\rho,\mu}^\ep(\mathfrak m,\mathfrak n,c)}{|c|^{2s}}
    = \sum_{c = 1}^\infty \frac{\re S_{\rho,\mu}^\ep(\mathfrak m,\mathfrak n,c)}{c^{2s}},
\end{equation}
where we have used \eqref{eq:kloo-neg-s-conjugate} in the second equality.

\begin{proposition} \label{prop:trace-modified-selberg-kloo-zeta}
    With the assumptions of the previous proposition, let $\re s > 1$. Then
    \begin{equation}
        \Tr_{D,d}^{\mu \rho,\ep}(P_m^\ep(\cdot,s)) = \sqrt{2N} C(s) \sum_{u\mid m} \pfrac Du u^{-s} Z_{\rho\frac mu,\mu}^\ep \left(\mathfrak D\frac{m^2}{u^2},\mathfrak d,\frac s2+\frac 14\right) + H(s),
    \end{equation}
    where $C(s)$ is defined in \eqref{eq:C(s)} and $H(s)$ is analytic in $\re s > 0$.
\end{proposition}

\begin{proof}
    We first observe in both cases $\sigma = 0,1$ that
    \[
        \re(i^{-\sigma} T_m^{\mu\rho}(d,D,c)) = \re(i^{-\sigma} T_{-\ep m}^{\mu\rho}(d,D,c)).
    \]
    Thus, by Proposition~\ref{prop:TeqS} we have
    \begin{align}
        \sum_{c=1}^\infty \frac{\re(i^{-\sigma} T_m^{\mu\rho}(d,D,c))}{c^s} 
        &= \sqrt{2N} \sum_{c=1}^\infty c^{-s} \sum_{\substack{u\mid c \\ u \mid m}} \pfrac Du \sqrt{\frac uc} \re S_{\rho \frac mu,\mu}^\ep\left(\mathfrak D\frac{m^2}{u^2},\mathfrak d,\frac cu\right) \\
        &= \sqrt{2N} \sum_{u\mid m} \pfrac Du u^{-s} \sum_{c=1}^\infty \frac{\re S_{\rho \frac mu,\mu}^\ep\left(\mathfrak D\frac{m^2}{u^2},\mathfrak d,c\right)}{c^{s+\frac 12}}.
    \end{align}
    Proposition~\ref{thm:traces-modified-selberg} completes the proof.
\end{proof}

\section{The spectral theory of the hyperbolic Laplacian} \label{sec:spec}

In this section we prove that the Kloosterman zeta function $Z_{\rho,\mu}^\ep(\mathfrak m,\mathfrak n,s)$ has a meromorphic continuation to a neighborhood of the half line $\{\frac 12+ir : r\in \R\setminus\{0\}\}$ and we determine the residues at the spectral points $\frac 12+ir$, where $r\in \R$.
Although much of the previous section required the specific lattice \eqref{eq:rank-one-lattice}, the results of this section apply uniformly for any lattice and any weight. 
The general Kloosterman zeta function is defined analogously for $\alpha,\beta\in L'/L$:
\begin{equation} \label{eq:Kloosterman-zeta-function-def}
    Z_{\alpha,\beta}(\mathfrak m,\mathfrak n,s) = \frac 12 \sum_{c\neq 0} \frac{S_{\alpha,\beta}(\mathfrak m,\mathfrak n,c)}{|c|^{2s}}.
\end{equation}
We follow the basic outline of Section~8 of \cite{DIT-Geom}.
The spectral theory of the hyperbolic Laplacian is worked out by Hejhal in \cite{Hejhal}\footnote{That book is divided into three main parts (called Versions A, B, and C), with each part dealing with a more general setup than the preceding one. 
See page 8 for descriptions of each version.
The calculations are done in full detail for Version A; for Versions B and C, Hejhal lists the differences that arise from the broader assumptions. Our setup matches Version C.} in great generality.
All page numbers in this section refer to that work.
Another good reference is \cite{Fay} (especially Section~3).

Let $\tilde \Gamma = \Mp_2(\Z)$ and $\Gamma = \SL_2(\Z)$, and for $\mathfrak g = (M,\phi)\in \tilde \Gamma$, let
\begin{equation}
    j_{\g}(z) = \frac{\phi(z)}{|\phi(z)|}.\label{eq:aut-fac}
\end{equation}
For $\re s>1$ and $z\not\equiv z'\pmod{\Gamma}$ the automorphic Green function (also called the resolvent kernel) is defined as 
\begin{equation}
    G(z,z',s) = \tfrac 14\sum_{\mathfrak g \in \tilde \Gamma} \rho_L(\mathfrak g) j_{\g}(z')^{2k} k_s(z,M z'),\label{def:Green-fun}
\end{equation}
where $\mathfrak g = (M,\phi)$ and $k_s(z,z')$ is given on page 350. Note that $G(z,z',s)$ is a matrix. 
It satisfies the relations
\begin{gather}
    G(z,z',\bar s) = \overline{G(z',z,s)}^T \label{eq:G-swap-zz'} \\
    G(M_1z, M_2 z', s) = j_{\g_1}(z)^{2k} \rho_L(\mathfrak g_1) G(z,z',s) \rho_L(\mathfrak g_2)^{-1} j_{\g_2}(z')^{-2k}.
\end{gather}
Furthermore,
\begin{equation}
    (\Delta_k + s(1-s)) \int_{\mathcal F} G(z, z',s) u(z') d\mu(z') = u(z)
\end{equation}
for any $u\in \mathcal L_k(\rho_L)$, the Hilbert space of weight $k$ forms of type $\rho_L$ with respect to the Petersson inner product (see Proposition~10.3 on page 98 and the discussion on page 385).

In the next lemma, we compute the Fourier coefficients (in the $z'$ variable) of $G(z,z',s)$ in terms of the vector-valued Niebur Poincar\'e series with seed function $\Phi_{\mathfrak n}(z,s)=\varphi_{\mathfrak n}(y,s)e(\mathfrak nx)$, where
\begin{equation}
    \varphi_{\mathfrak n}(y,s) = 
    \begin{dcases}
        \frac{\Gamma(s - \frac k2\sgn(\mathfrak n))}{4\pi|\mathfrak n|\Gamma(2s)} M_{\frac k2\sgn(\mathfrak n), s-\frac 12}(4\pi|\mathfrak n|y) & \text{ if } \mathfrak n \neq 0, \\
        y^s & \text{ if } \mathfrak n = 0.
    \end{dcases}
\end{equation}
\begin{lemma} \label{lem:fourier-coeff-G-is-F}
    Let $\alpha\in L'/L$ and let $\mathfrak n\in \Z+q(\alpha)$.
    If $\mathfrak n\neq 0$ and if $y'$ is sufficiently large, then
    \begin{equation} \label{eq:Niebur-poincare-int-G}
         \int_0^1 G(z,z',s) \e_\alpha e(\mathfrak nx') \, dx' = - F_{\alpha,\mathfrak n}(z,s) W_{\frac k2\sgn(\mathfrak n), s-\frac 12}(4\pi|\mathfrak n|y'),
    \end{equation}
    where, for $\re s>1+\frac 12|k|$, $F_{\alpha,\mathfrak n}(z,s)$ is the Niebur Poincar\'e series
    \begin{equation}
        F_{\alpha,\mathfrak n}(z,s) = \tfrac 14\sum_{\mathfrak g\in \langle T \rangle \backslash \tilde \Gamma} (\Phi_{\mathfrak n}(z, s) \e_\alpha) \sl_k \mathfrak g = \tfrac 14\sum_{\mathfrak g\in \langle T \rangle \backslash \tilde \Gamma} j_{\g}(z)^{-2k} \rho_L(\g)^{-1} \Phi_{\mathfrak n}(Mz,s) \e_\alpha.\label{eq:vv-niebur-poincare}
    \end{equation}
\end{lemma}

\begin{proof}
We roughly follow the discussion on page 271 (see also the proof of Theorem~3.1 of \cite{Fay}).
By \eqref{eq:G-swap-zz'} we have
\begin{align}
    \int_0^1 G(z,z',s) \e_\alpha e(\mathfrak nx') \, dx' 
    &= \int_0^1 \overline{G(z',z,\bar s)}^T \e_\alpha e(\mathfrak nx') \, dx' \\
    &= \tfrac 14\sum_{\mathfrak \g \in \tilde \Gamma} j_{\mathfrak g}(z)^{-2k} \rho_L(\mathfrak g)^{-1} \e_\alpha \int_0^1 \overline{k_{\bar s}(z',Mz)} e(\mathfrak nx') \, dx',
\end{align}
where $\mathfrak g = (M,\phi)$.
We replace each $\g$ with $T^{-m}\g$, where $m\in \Z$ and $\g \in \langle T \rangle \backslash \tilde \Gamma$.
Then, since $k_s(z+m,z'+m) = k_s(z,z')$, $j_{T^{-m}\g}(z) = j_{\g}(z)$, and $\rho_{L}(T^{-m}\g)=\rho_{L}(T^{-m})\rho_{L}(\g)$, the expression above equals
\begin{multline}
     \tfrac 14\sum_{\g \in \langle T \rangle \backslash \tilde \Gamma}\sum\limits_{m\in \Z} j_{T^{-m}\g}(z)^{-2k} \rho_L(T^{-m}\g)^{-1} \e_\alpha \int_0^1 \overline{k_{\bar s}(z',T^{-m}Mz)} e(\mathfrak nx') \, dx'\\
     =\tfrac 14\sum_{\mathfrak g\in \langle T \rangle \backslash \tilde \Gamma} j_{\mathfrak g}(z)^{-2k} \rho_L(\mathfrak g)^{-1}  \sum_{m\in \Z} \rho_L(T)^m \e_\alpha \int_0^1 \overline{k_{\bar s}(z'+m,Mz)} e(\mathfrak nx') \, dx'.
\end{multline}
By \eqref{eq:rho-T-transform} we have
\[
    \rho_L(T^m) \e_\alpha e(\mathfrak nx') = e(mq(\alpha)) \e_\alpha e(\mathfrak nx') = \e_\alpha e(\mathfrak n(x'+m)).
\]
Thus
\begin{align}
    \int_0^1 G(z,z',s) \e_\alpha e(\mathfrak nx') \, dx' = \tfrac 14\sum_{\mathfrak g\in \langle T \rangle \backslash \tilde \Gamma} j_{\mathfrak g}(z)^{-2k} \rho_L(\mathfrak g)^{-1} \e_\alpha \int_{-\infty}^{\infty} \overline{k_{\bar s}(z',Mz)} e(\mathfrak nx') \, dx'.
\end{align}
By Lemma~5.1 on page 351 (see also \S13.1 and \S13.14 of \cite{NIST:DLMF}) we have
\[
    \int_{-\infty}^{\infty} \overline{k_{\bar s}(x'+iy',w)} e(\mathfrak nx') \, dx' = -\Phi_{\mathfrak n}(w,s)\Psi_{\mathfrak n}(y',s),
\]
where
\[
    \Psi_{\mathfrak n}(y',s) = 
    \begin{dcases}
        W_{\frac k2\sgn(\mathfrak n),s-\frac 12}(4\pi|\mathfrak n|y') & \text{ if } \mathfrak n\neq 0, \\
        \frac{(y')^{1-s}}{2s-1}  & \text{ if } \mathfrak n = 0.
    \end{dcases}
\]
Equation \eqref{eq:Niebur-poincare-int-G} follows.
\end{proof}

Let $u_1,u_2,\ldots$ be an orthonormal basis of the subspace of $\mathcal L_k(\rho_L)$ corresponding to the discrete spectrum, with
\[
    (\Delta_k + \lambda_j) u_j = 0.
\]
Write $\lambda_j = \frac 14+r_j^2$; then $r_j$ may be real or purely imaginary. 
There may be finitely many exceptional eigenvalues satisfying $\lambda_j < \frac 14$ (i.e.~$r_j \in i\R$), but for those satisfying $\lambda_j \geq \frac 14$ the corresponding eigenfunctions are cusp forms.
The meromorphic continuation in $s$ of $G(z,z',s)$ is given on page 319 (see also the discussion on page 414), where we find that
\begin{equation} \label{eq:resolvent-kernel-analytic-continuation}
    G(z,z',s) = G(z,z',a) + \sum_{j=1}^\infty (\nu(s,r_j) - \nu(a,r_j)) u_{j}(z) \bar u_{j}(z')^T + \operatorname{Eis},
\end{equation}
where $\operatorname{Eis}$ is an Eisenstein contribution whose precise definition is not important for us here, $a>1+\frac 12|k|$ and
\[
    \nu(s,r) = \frac{1}{s(1-s) - (\frac 14+r^2)}.
\]
By \eqref{eq:Niebur-poincare-int-G}, the poles of $F_{\alpha,\mathfrak n}(z,s)$ are contained in the poles of $G(z,z',s)$.
From \eqref{eq:resolvent-kernel-analytic-continuation} it follows (see Corollary~3.6 on page 253) that for any nonzero real $r$ we have
\begin{equation}
    G(z,z',s) = \frac{1}{(s-\tfrac 12-ir)(1-2s)} \sum_{u \in \mathcal B_{r}} u(z) \bar u(z')^T + O(1)
\end{equation}
for $s$ near $\frac 12+ir$.
Here, for simplicity, we have written $\mathcal B_r$ for the orthonormal basis $\mathcal B_{k,r}(\rho_L)$ of $\mathcal V_{k,r}(\rho_L)$ (the sum is empty if $\mathcal V_{k,r}(\rho_L) = \{0\}$).
Suppose that $0\neq \mathfrak m \in \Z+q(\alpha)$.
Then from \eqref{eq:Niebur-poincare-int-G} and \eqref{eq:Fourier-exp-coeffs} it follows that
\begin{equation}\label{eq:residue-NP}
    \Res_{s=\frac 12+ir} (2s-1) F_{\alpha,\mathfrak m}(z,s)  = \sum_{\psi \in \mathcal B_{r}} \overline{b_{\alpha}(\mathfrak m)} \psi(z),
\end{equation}
where $b_{\alpha}(\mathfrak m)$ is the $(\alpha,\mathfrak m)$ Fourier coefficient of $\psi$.
By equating Fourier coefficients on each side above, we obtain the following result.

\begin{lemma} \label{lem:residue-of-Phi}
    Let $\alpha,\beta\in L'/L$ and suppose that $\mathfrak m\in \Z+q(\alpha)$ and $\mathfrak n\in \Z+q(\beta)$ with $\mathfrak m\mathfrak n\neq 0$.
Let $Q_{\alpha,\beta}(\mathfrak m,\mathfrak n,s)$ denote the $(\beta,\mathfrak n)$ Fourier coefficient of $F_{\alpha,\mathfrak m}(z,s)$, i.e.
\[
    Q_{\alpha,\beta}(\mathfrak m,\mathfrak n,s) W_{\frac k2\sgn(\mathfrak n),s-\frac 12}(4\pi|\mathfrak n|y) = \int_0^1 F_{\alpha,\mathfrak m}(z,s)^T \e_\beta e(-\mathfrak nx)\, dx.
\]
(If $\mathfrak m = \mathfrak n$, also subtract $\frac 12(\delta_{\alpha,\beta} + (-1)^\sigma\delta_{-\alpha,\beta})
    \varphi_{\mathfrak m}(y,s)$ from the right-hand side.)
Then
\[
    \Res_{s=\frac 12+ir} (2s-1) Q_{\alpha,\beta}(\mathfrak m,\mathfrak n,s) = \sum_{\psi\in \mathcal B_r} \overline{b_{\alpha}(\mathfrak m)} b_{\beta}(\mathfrak n).
\]
\end{lemma}

We can work out an explicit expression for $Q_{\alpha,\beta}(\mathfrak m,\mathfrak n,s)$ when $\re s$ is sufficiently large.

\begin{lemma}
    Let $\alpha,\beta\in L'/L$ and suppose that $\mathfrak m\in \Z+q(\alpha)$ and $\mathfrak n\in \Z+q(\beta)$ with $\mathfrak m\mathfrak n\neq 0$.
    Suppose that $\re s > 1+\frac 12|k|$.
    Then with $Q_{\alpha,\beta}(\mathfrak m,\mathfrak n,s)$ as in Lemma~\ref{lem:residue-of-Phi}, we have
    \begin{multline} \label{eq:Phi-formula}
        Q_{\alpha,\beta}(\mathfrak m,\mathfrak n,s) \\= \frac{\Gamma(s-\frac k2\sgn(\mathfrak m))}{2\Gamma(s+\frac k2\sgn(\mathfrak n))\sqrt{|\mathfrak m\mathfrak n|}} 
        \sum_{c>0} \frac{\re S_{\alpha,\beta}(\mathfrak m,\mathfrak n,c)}{c}
        \begin{cases}
            J_{2s-1}\pfrac{4\pi \sqrt{|\mathfrak m\mathfrak n|}}{c} & \text{ if } \mathfrak m\mathfrak n>0, \\
            I_{2s-1}\pfrac{4\pi \sqrt{|\mathfrak m\mathfrak n|}}{c} & \text{ if } \mathfrak m\mathfrak n<0.
        \end{cases}
    \end{multline}
\end{lemma}

\begin{proof}
    Let $\tilde \Gamma_\infty = \langle T,Z \rangle$.
    Each element of $\tilde\Gamma_\infty$ is of the form $T^\ell Z^j$ where $\ell\in \Z$ and $0\leq j\leq 3$.
    Since $\e_\alpha \sl_k Z = (-1)^\sigma \e_{-\alpha}$ we can write
    \[
        F_{\alpha,\mathfrak m}(z,s) = \sum_{\mathfrak g \in \tilde \Gamma_\infty \backslash \tilde \Gamma} (\Phi_{\mathfrak m}(z,s) \e_\alpha') \sl_k \mathfrak g,
    \]
    where $\e_\alpha' = \frac 12(\e_\alpha + (-1)^\sigma \e_{-\alpha})$.
    Then
    \begin{equation}
        \int_0^1 F_{\alpha,\mathfrak m}(z,s)^T \e_\beta e(-\mathfrak nx)\, dx = \sum_{\mathfrak g \in \tilde \Gamma_\infty \backslash \tilde \Gamma} (\e_\alpha')^T \bar\rho_L(\mathfrak g) \e_\beta \int_0^1 j_{\g}(z)^{-2k} \Phi_{\mathfrak m}(Mz,s) e(-\mathfrak nx) \, dx.
    \end{equation}
    Write $M=\pmatrix abcd$ as usual.
    The map $M \mapsto (M,\sqrt{cz+d})$ is a bijection $\Gamma_\infty \backslash \Gamma \to \tilde \Gamma_\infty \backslash \tilde \Gamma$, where $\Gamma = \SL_2(\Z)$ and $\Gamma_\infty = \{\pm \pmatrix 1\ell01 : \ell \in \Z\}$.
    Each coset in $\Gamma_\infty \backslash \Gamma$ is uniquely determined by the bottom row $(c,d)$ of one of its representatives with $c\geq 0$.
    Thus
    \begin{multline}
        \int_0^1 F_{\alpha,\mathfrak m}(z,s)^T \e_\beta e(-\mathfrak nx)\, dx = \tfrac 12(\delta_{\alpha,\beta} + (-1)^\sigma\delta_{-\alpha,\beta}) \delta_{\mathfrak m,\mathfrak n} \Phi_{\mathfrak m}(iy,s) \\
        + \sum_{c>0} \sum_{\substack{d\in \Z \\ (c,d)=1}} (\e_\alpha')^T \bar\rho_L(M) \e_\beta \int_0^1 \pfrac{cz+d}{|cz+d|}^{-k} \Phi_{\mathfrak m}(Mz,s) e(-\mathfrak nx) \, dx \label{eq:F-fourier-computation-1},
    \end{multline}
    where $M=\pmatrix abcd$ is any matrix with bottom row $(c,d)$ and $\rho_L(M)$ means $\rho_L((M,\sqrt{cz+d}))$.
    For $c>0$ we can write
    \[
        \frac{az+b}{cz+d} = \frac{a}{c} - \frac{1}{c^2(z+d/c)}.
    \]
    We make the change of variable $x\mapsto x - d/c$ in the integral above.
    Then, since the quantity
    \[
        \rho_L(M) e\pfrac{\mathfrak ma+\mathfrak nd}{c}
    \]
    is unchanged by $d\mapsto d+c$, we find that the sum in \eqref{eq:F-fourier-computation-1} equals
    \begin{multline}
        \tfrac 12\sum_{c>0} \int_{-\infty}^{\infty} \pfrac{z}{|z|}^{-k} \varphi_{\mathfrak m}\left(\frac{y}{c^2|z|^2},s\right) e\pfrac{-\mathfrak mx}{c^2|z|^2}  e(-\mathfrak nx) \, dx \\
        \times \sum_{\substack{d\bmod c \\ (c,d)=1}} \left( \bar\rho_{\alpha\beta}(M) + (-1)^\sigma \bar\rho_{-\alpha\beta}(M) \right) e\pfrac{\mathfrak ma+\mathfrak nd}{c}. \label{eq:F-fourier-computation-2}
    \end{multline}
    By \eqref{eq:rho-neg-a-d}, the sum on $d$ equals
    \[
        2i^k\re S_{\alpha,\beta}(\mathfrak m,\mathfrak n,c).
    \]
    For the integral, we make the change of variable $x\mapsto -\sgn(\mathfrak m)yx$.
    Then Lemma~5.5 on page 357 yields equation \eqref{eq:Phi-formula}.
\end{proof}

The Bessel functions $J_\nu(x)$ and $I_\nu(x)$ share the same first-order behavior near $x=0$, namely
\begin{equation}
    J_\nu(x), I_\nu(x) = \frac{1}{\Gamma(\nu+1)} \pfrac x2^\nu + O(x^{\nu+2}).
\end{equation}
From this it follows that
\begin{equation}
    Q_{\alpha,\beta}(\mathfrak m,\mathfrak n,s) = (2\pi)^{2s-1}|\mathfrak m\mathfrak n|^{s-1}\frac{\Gamma(s-\frac k2\sgn(\mathfrak m))}{2\Gamma(s+\frac k2\sgn(\mathfrak n))\Gamma(2s)} Z_{\alpha,\beta}(\mathfrak m,\mathfrak n,s) + H_{\alpha,\beta}(\mathfrak m,\mathfrak n,s),
\end{equation}
where $H_{\alpha,\beta}(\mathfrak m,\mathfrak n,s)$ is holomorphic in a neighborhood of $\{\frac 12+ir : r\in \R\setminus\{0\}\}$ and $Z_{\alpha,\beta}(\mathfrak m,\mathfrak n,s)$ is the Kloosterman zeta function \eqref{eq:Kloosterman-zeta-function-def}. This zeta function inherits its meromorphic continuation from that of $Q_{\alpha,\beta}(\mathfrak m,\mathfrak n,s)$, and this yields the following proposition.
\begin{proposition} \label{prop:Residue-Kloosterman-Zeta} The Kloosterman zeta function $Z_{\alpha,\beta}(\mathfrak m,\mathfrak n,s)$ has at most simple poles at the spectral points $s=\frac 12+ir$, $r\in \R\setminus \{0\}$, for which $\mathcal V_{k,r}(\rho_L) \neq \{0\}$. 
If $\mathcal B_r = \mathcal B_{k,r}(\rho_L)$ is an orthonormal basis of $\mathcal V_{k,r}(\rho_L)$ then
\begin{equation}\label{Residue-Kloosterman-Zeta}
    \Res_{s=\frac 12+ir} Z_{\alpha,\beta}(\mathfrak m,\mathfrak n,s) 
    = 2(2\pi)^{-2ir}|\mathfrak m\mathfrak n|^{\frac 12-ir}\frac{\Gamma(\frac 12+ir+\frac k2\sgn(\mathfrak n))\Gamma(2ir)}{\Gamma(\frac 12+ir-\frac k2\sgn(\mathfrak m))} \sum_{\psi\in \mathcal B_r} \overline {b_{\alpha}(\mathfrak m)} b_{\beta}(\mathfrak n).
\end{equation}
\end{proposition}

\section{Residues of traces of Selberg Poincar\'e series}
\label{sec:residues}
In this section we combine equation \eqref{eq:residue-modified-selberg-poincare}, Proposition~\ref{prop:trace-modified-selberg-kloo-zeta}, and Proposition~\ref{prop:Residue-Kloosterman-Zeta} to complete the proof of Theorem~\ref{thm:main-katok-sarnak}.
We briefly recall the relevant assumptions.
The discriminants $d,D$ satisfy $d \equiv \mu^2 \pmod{4N}$ and $D\equiv \rho^2 \pmod{4N}$, and $D$ is a fundamental discriminant.
The lattice $L$ satisfies \eqref{eq:rank-one-lattice} and $\mathfrak D = \frac{\ep D}{4N}$ and $\mathfrak d = \frac{\ep d}{4N}$.
For nonzero $r\in \R$, the set $\mathcal H_r^\ep$ is any orthogonal basis of $\mathcal U_r^\ep$, containing elements $\varphi$ with Fourier coefficients $a(m)$, where $m$ denotes a positive integer.
Similarly, the set $\mathcal B_{k,r}(\rho_L)$ is any orthonormal basis of $\mathcal V_{k,r}(\rho_L)$, containing elements $\psi$ with Fourier coefficients $b_\mu(\mathfrak n)$.
Here $k=\frac 12$ and we are primarily interested in the spectral parameter $\frac r2$ in this case, so for simplicity we set 
\[
    \mathcal B_r^\ep = \mathcal B_{\frac 12,\frac r2}(\rho_L).
\]

When the discriminant is a square, the cycle integrals
are initially defined for $\re s>1$, then extended by meromorphic continuation, as in \cite{ILT}.
The interchange of residues and cycle integrals is
justified by truncating the geodesics and integrating the constant Fourier terms
at the cusps explicitly.
Since the residues of the
Poincar\'e series at the spectral points under
consideration decay at the cusps, the continued contributions
of these constant terms are holomorphic there.

Observe that for any function $f$ we have
\[
    \Res_{s=\frac 12+ir} f(\tfrac s2+\tfrac 14) = 2 \Res_{s=\frac 12+\frac{ir}{2}} f(s).
\]
Thus \eqref{eq:residue-modified-selberg-poincare} and Proposition~\ref{prop:trace-modified-selberg-kloo-zeta} together yield
\begin{multline}
    i^{-\sigma}(4\pi m)^{\frac 12-ir} \frac{\Gamma(2ir)}{\Gamma(\frac 12+ir)} \sum_{\varphi \in \mathcal H_r^\ep} \frac{\bar a(m)}{\langle \varphi,\varphi \rangle} \Tr_{D,d}^{\mu\rho,\ep}(\varphi) \\
    = 2\sqrt{2N} C(\tfrac 12+ir) \sum_{u\mid m} \pfrac Du u^{-\frac 12-ir} \Res_{s=\frac 12+\frac{ir}{2}} Z_{\rho \frac mu,\mu}^\ep \left(\mathfrak D\frac{m^2}{u^2},\mathfrak d,s\right).
\end{multline}
Using Proposition~\ref{prop:Residue-Kloosterman-Zeta}, we conclude that
\begin{equation} \label{eq:sum-phi-Tr-phi-eq-divisor-sum}
    \sum_{\varphi \in \mathcal H_r^\ep} \frac{\bar a(m)}{\langle \varphi,\varphi \rangle} \Tr_{D,d}^{\mu\rho,\ep}(\varphi)
    =
    K(r) \sqrt{m} \sum_{u\mid m} \pfrac Du u^{-\frac 32} \sum_{\psi \in \mathcal B_r^\ep} \overline{b}_{\rho \frac mu}\left(\mathfrak D\frac{m^2}{u^2}\right) b_\mu(\mathfrak d),
\end{equation}
where
\[
    K(r) = i^\sigma 2^{\frac 32+ir}N^{\frac 12}\pi^{-\frac 12} C(\tfrac 12+ir) |\mathfrak d\mathfrak D|^{\frac 12-\frac {ir}2} \frac{\Gamma(\frac 12+\frac{ir}2+\frac 14\sgn(\mathfrak d)) \Gamma(ir)\Gamma(\frac 12+ir)}{\Gamma(\frac 12+\frac{ir}2-\frac 14\sgn(\mathfrak D)) \Gamma(2ir)}.
\]
Observe that $\sgn \mathfrak D = \ep \sgn D$.
By Legendre's duplication formula and \eqref{eq:C(s)}, $K(r)$ does not depend on $r$, specifically
\begin{equation}
    K(r) = K = 
    i^\sigma \frac{|dD|^{\frac 34}}{N}.
\end{equation}

The right-hand side of \eqref{eq:sum-phi-Tr-phi-eq-divisor-sum} resembles the formula for the coefficients of the Shimura lift \eqref{Shimura-Fourier-Coeff-def}.
Indeed, if $a_D(m)$ denotes the $m$-th Fourier coefficient of $\Shim^\rho_D \psi$ then \eqref{eq:sum-phi-Tr-phi-eq-divisor-sum} becomes
\[
    \sum_{\varphi \in \mathcal H_r^\ep} \frac{\bar a(m)}{\langle \varphi,\varphi \rangle} \Tr_{D,d}^{\mu\rho,\ep}(\varphi)
    =
    i^\sigma \frac{|dD|^{\frac 34}}{N} \sum_{\psi \in \mathcal B_r^\ep} \bar a_D(m) b_\mu(\mathfrak  d).
\]
To obtain $\Shim_D^\rho \psi$, we multiply both sides of this equation by $2W_{0,ir}(4\pi m y)\overline{\cs}(2\pi m x)$ and sum over all positive integers $m$, where $\cs$ is defined by \eqref{eq:cs-def}.
Then
\begin{equation}\label{eq:sum-phi-Tr-phi-eq-Shimura-sum}
  \sum_{\varphi \in \mathcal H_r^\ep} \langle \varphi,\varphi \rangle^{-1} \Tr_{D,d}^{\mu\rho,\ep}
    (\varphi) \overline{\varphi}
    =
    i^\sigma\frac{|dD|^{\frac 34}}{N} \sum_{\psi \in \mathcal B_r^\ep} b_\mu(\mathfrak d) \, \overline{\Shim_D^\rho\psi}.  
\end{equation}
It follows that
\begin{equation} \label{eq:sum-shim-is-modular}
    \sum_{\psi \in \mathcal B_r^\ep} \bar b_\mu(\mathfrak  d) \Shim_D^\rho\psi \in \mathcal U_r^\ep.
\end{equation}
The next lemma shows that each $\Shim_{D}^{\rho} \psi$ is a cusp form of weight $0$ in $\mathcal U_r^\ep$.
This, together with Proposition~\ref{prop:shim-hecke-equivariant}, proves Theorem~\ref{thm:main-shimura}.

\begin{lemma}\label{Shim-D-rho-psi-cusp}
Let $\rho,D$ be as above. Then for each $\psi$ in $\mathcal V = \mathcal V_{\frac 12,\frac r2}(\rho_L)$, the function $\Shim_{D}^{\rho} \psi$ is a cusp form of weight $0$ in $\mathcal U_r^\ep$.
\end{lemma}
\begin{proof}
We adapt an argument of Bir\'o \cite[p.~129]{biro}. 
The proof simplifies here because \eqref{eq:sum-shim-is-modular} involves Fourier coefficients of both signs, while the corresponding identity in \cite{biro} involves only those of positive index.
Say that a pair $(\mu,d)$ is admissible if $d$ is a nonzero integer with $d\equiv\mu^2\pmod{4N}$, and let $\mathfrak d=\frac{\varepsilon d}{4N}$. 
As $(\mu,d)$ runs over all admissible pairs, $(\mu,\mathfrak d)$ runs over all indices in the Fourier expansion \eqref{eq:psi-fourier-exp-rank-1}.
For each admissible $(\mu,d)$, let $f_{\mu,d}$ denote the linear functional given by $f_{\mu,d}(\psi) = b_{\psi,\mu}(\mathfrak d)$, where we have written $b_\mu(\mathfrak d)$ as $b_{\psi,\mu}(\mathfrak d)$ to emphasize the dependence on $\psi$.
By the Riesz representation theorem, for each admissible $(\mu,d)$ there is a unique $u_{\mu,d}\in\mathcal V$ such that $b_{\psi,\mu}(\mathfrak d) = f_{\mu,d}(\psi) = \langle\psi,u_{\mu,d}\rangle$ for every $\psi\in\mathcal V$. 
If $\psi$ is orthogonal to every $u_{\mu,d}$, then all of its Fourier coefficients vanish, so $\psi=0$. 
Thus the $u_{\mu,d}$ span $\mathcal V$.
Expanding $u_{\mu,d}$ in the orthonormal basis $\mathcal B_r^\varepsilon$, we
find that
\[
  u_{\mu,d} = \sum_{\psi\in\mathcal B_r^\varepsilon}\langle u_{\mu,d},\psi\rangle\,\psi = \sum_{\psi\in\mathcal B_r^\varepsilon} \overline{b}_\mu(\mathfrak d)\,\psi.
\]
Since $\mathrm{Shim}_D^\rho$ is linear, \eqref{eq:sum-shim-is-modular} shows that $\mathrm{Shim}_D^\rho u_{\mu,d}\in\mathcal U_r^\varepsilon$ for every admissible $(\mu,d)$. 
The lemma follows because the $u_{\mu,d}$ span $\mathcal V$.
\end{proof}

Now suppose that the basis $\mathcal B_r^\ep$ in \eqref{eq:sum-phi-Tr-phi-eq-Shimura-sum} is chosen so that each $\psi$ is an eigenform of the Hecke operators $T_{p^2}$ for $p\nmid 2N$.
Then by Proposition~\ref{prop:shim-hecke-equivariant} each $\Shim_D^\rho \psi$ is a weight $0$ eigenform of the Hecke operators $T_p$ for $p\nmid 2N$.
In the next lemma, we use the strong multiplicity one theorem to obtain information about the individual coefficients of the sum on the left-hand side of \eqref{eq:sum-phi-Tr-phi-eq-Shimura-sum}.

\begin{lemma} \label{lem:multiplicity-one}
    Suppose that $\varphi_0\in \mathcal H_r^\ep$ is a Hecke normalized newform with $T_p \varphi_0 = \lambda_p \varphi_0$ for all $p$.
    Suppose that $\mathcal S \subseteq \mathcal U_r^\ep$ is a set of Hecke eigenforms for $T_{p}$ for all $p\nmid 2N$.
    For any coefficients $a_\varphi, b_f \in \C$, if
    \[
        \sum_{\varphi \in \mathcal H_r^\ep} a_\varphi \varphi = \sum_{f \in \mathcal S} b_f f
    \]
    then
    \begin{equation} \label{eq:multiplicity-one-lemma}
        a_{\varphi_0} = \sum_{f \in \mathcal S(\varphi_0)} b_f a_f(1),
    \end{equation}
    where $a_f(1)$ is the leading Fourier coefficient of $f$ and $\mathcal S(\varphi_0)$ is the set of $f\in \mathcal S$ such that $T_p f = \lambda_p f$ for all $p \nmid 2N$.
\end{lemma}

\begin{proof}
    Suppose that $p\nmid 2N$. 
    Since $T_p$ is self-adjoint with respect to the Petersson inner product, its eigenvalues are real and we have
    \[
        \lambda_p \langle f, \varphi_0 \rangle = \langle f, T_p \varphi_0 \rangle = \langle T_p f, \varphi_0 \rangle = \omega_p \langle f, \varphi_0 \rangle,
    \]
    where $T_p f = \omega_p f$.
    It follows that $\varphi_0$ is orthogonal to $f$ if there exists a $p\nmid 2N$ with $\lambda_p \neq \omega_p$.
    Therefore
    \begin{equation} 
        a_{\varphi_0} \langle \varphi_0,\varphi_0 \rangle = \sum_{\varphi \in \mathcal H_r^\ep} a_\varphi \langle \varphi, \varphi_0\rangle = \sum_{f\in \mathcal S(\varphi_0)} b_f \langle f, \varphi_0\rangle.
    \end{equation}
    By the strong multiplicity one theorem for $\Gamma_0(N)$ \cite[Theorem~13.3.9]{cs} each $f\in \mathcal S(\varphi_0)$ is a multiple of $\varphi_0$, and since $\varphi_0$ is Hecke normalized with leading coefficient $1$, we conclude that \eqref{eq:multiplicity-one-lemma} is true.
\end{proof}

Suppose that $\varphi$ is a Hecke normalized newform.
Since the leading coefficient of $\Shim_D^\rho \psi$ is $b_\rho(\mathfrak D)$, we conclude from Lemma~\ref{lem:multiplicity-one} that
\begin{equation}
    \langle \varphi,\varphi \rangle^{-1}\Tr_{D,d}^{\mu\rho,\ep}(\varphi)
    = i^\sigma\frac{|dD|^{\frac 34}}{N} \sum_{\psi \in \mathcal B(\varphi)} \bar b_\rho(\mathfrak  D) b_\mu(\mathfrak  d),
\end{equation}
where $\mathcal B(\varphi)$ is an orthonormal basis of the subspace of $\mathcal V_{1/2, r/2}(\rho_L)$ comprising cusp forms $\psi$ satisfying $\Shim_D^\rho \psi = b_\rho(\mathfrak D) \varphi$, chosen to consist of simultaneous eigenforms for $T_{p^2}$ with $p\nmid 2N$.
This completes the proof of Theorem~\ref{thm:main-katok-sarnak}.

\section{Twisted $L$-values} \label{sec:l-values}

In this section we restrict to the square discriminant case $d=D$ and interpret the traces $\Tr_{d,d}^\ast(\varphi)$ as central values of twisted $L$-functions.
When $d=D$ is fundamental and $d \equiv \rho^2 \pmod{4N}$, the formula of Theorem~\ref{thm:main-katok-sarnak} becomes
\[
    \langle \varphi,\varphi \rangle^{-1} \Tr_{d,d}^{\rho^2,\ep}(\varphi) = i^\sigma\frac{|d|^{\frac 32}}{N} \sum_{\psi \in \mathcal B(\varphi)} |b_\rho(\mathfrak d)|^2.
\]
If $(d,N) = 1$ then a complete set of representatives for $\Gamma\backslash \mathcal Q_{d^2}^{\rho^2}$ is given by
\[
    \left\{ Q_\mu = [0,d,\mu] : 0\leq \mu < |d| \right\}.
\]
Furthermore, $\chi_d(Q_\mu) = (\frac d\mu)$ and $C_{Q_{\mu}}$ is the vertical line $\re z = -\frac \mu d$ oriented upward if $d>0$ and downward if $d<0$.
Thus, the cycle integrals are essentially shifted Mellin transforms; to compute these, we will need the integral evaluation \cite[(13.18.9) and (10.43.19)]{NIST:DLMF}
\begin{equation} \label{eq:whittaker-integral}
    2\int_0^\infty W_{0,ir}(4\pi my)y^\alpha \, dy = \pi^{-\alpha-\frac 32}m^{-\alpha-1} \Gamma(\tfrac \alpha 2-\tfrac {ir}2+\tfrac 34) \Gamma(\tfrac \alpha 2+\tfrac {ir}2+\tfrac 34)
\end{equation}
when $\re(\alpha) > -\tfrac 32$.
In the calculation of the traces below, summing over these integrals introduces the following Gauss-type sum.

\begin{lemma} \label{lem:gauss}
    Let $d$ be a fundamental discriminant and for $\delta = \pm 1$ let
    \[
        h_{\delta}(x) = 
        \begin{cases}
            \cos x & \text{ if } \delta = 1, \\
            \sin x & \text{ if } \delta = -1.
        \end{cases}
    \]
    Then
    \begin{equation}
        \sum_{0\leq \mu < |d|} \pfrac d\mu h_\delta(2\pi \mu m/|d|) = 
        \begin{cases}
            \sqrt{|d|} \pfrac dm & \text{ if } \sgn(d) = \delta, \\
            0 & \text{ otherwise.}
        \end{cases}
    \end{equation}
\end{lemma}

\begin{proof}
    Let $G(m,d)$ denote the classical Gauss sum
    \[
    G(m,d) = \sum_{0\leq \mu < |d|} \pfrac d\mu e\pfrac{\mu m}{|d|} = \sqrt{|d|} \pfrac dm \times
    \begin{cases}
        1 & \text{ if } d>0,  \\
        i & \text{ if } d<0.
    \end{cases}
    \]
    Then
    \[
        \sum_{0\leq \mu < |d|} \pfrac d\mu h_\delta(2\pi \mu m/|d|) = \tfrac 12 i^\frac{\delta-1}{2}(G(m,d)+\delta G(-m,d)),
    \]
    and the result follows by checking cases.
\end{proof}

If $\ep d > 0$ then, uniformly for positive and negative $d$, we have
\begin{align}
    \Tr_{d,d}^{\rho^2,\ep}(\varphi) 
    &= \frac 1{2\sqrt \pi}\sum_{0\leq \mu < |d|} \pfrac d\mu \int_0^\infty \varphi(-\tfrac{ \mu}d+iy) \frac{dy}{y}.
\end{align}
We evaluate this expression by first inserting a factor of $y^s$ in the integrand, where $\re s > 1$.
Then we can integrate the Fourier expansion of $\varphi$ termwise, and we get 
\begin{multline}
    \sum_{0\leq \mu < |d|} \pfrac d\mu \int_0^\infty \varphi(-\tfrac{\mu}d+iy) y^{s-1} \, dy \\
    = 2\sum_{m=1}^\infty a(m) \sum_{0\leq \mu < |d|} \pfrac d\mu \cs(-2\pi m \mu/d) \int_0^\infty W_{0,ir}(4\pi m y) y^{s-1} \, dy,
\end{multline}
where $\cs$ is defined by \eqref{eq:cs-def}.
By Lemma~\ref{lem:gauss} and \eqref{eq:whittaker-integral} the latter expression equals
\begin{multline}
    2i^\sigma \sqrt{|d|} \sum_{m=1}^\infty \pfrac d{m} a(m)  \int_0^\infty W_{0,ir}(4\pi my) y^{s-1} \, dy \\
    = i^\sigma\pi^{-s-\frac 12}|d|^{\frac 12}  \Gamma(\tfrac s2+\tfrac {ir}2+\tfrac 14) \Gamma(\tfrac s2-\tfrac {ir}2+\tfrac 14) L(\varphi,d,s+\tfrac 12).
\end{multline}
Since $\varphi$ is a cusp form, it decays exponentially at both endpoints of each geodesic. 
Thus, the $s$-modification of $\Tr_{d,d}^{\rho^2,\ep}(\varphi)$ is entire in $s$. 
The identity therefore extends by analytic continuation, and we may evaluate it at $s=0$ to obtain
\[
    \Tr_{d,d}^{\rho^2,\ep}(\varphi) = \tfrac 1{2\pi} i^\sigma |d|^{\frac 12} |\Gamma(\tfrac 14 + \tfrac {ir}2)|^2 L(\varphi,d,\tfrac 12).
\]
This completes the proof of Theorem~\ref{thm:main-kohnen-zagier} in the case $\ep d > 0$.

If $\ep d < 0$, the calculation is similar so we omit some of the details. Let $\varphi' = \partial_z \varphi$. 
We have
\begin{align}
    \Tr_{d,d}^{\rho^2,\ep}(\varphi) = \frac{\sgn d}{2\sqrt\pi} \sum_{0\leq \mu < |d|} \pfrac d\mu \int_0^\infty \varphi'(-\tfrac{\mu}{d}+iy) \, dy.
\end{align}
The factor $\sgn d$ accounts for the orientation of the geodesic $Q_\mu$ when $d < 0$.
As before, we introduce a factor of $y^s$ in the integrand, with $\re s > 1$.
Since $\partial_z = \frac12(\partial_x - i\partial_y)$, we find that
\begin{equation}
    \sum_{0\leq \mu < |d|} \pfrac d\mu \int_0^\infty \varphi'(-\tfrac{\mu}{d}+iy) y^s \, dy = A - iB,
\end{equation}
where
\[
    A = 2\pi \sum_{m\geq 1} m a(m) \sum_{0\leq \mu < |d|} \pfrac d\mu \cs'(-2\pi m \mu/d) \int_0^\infty W_{0,ir}(4\pi m y)y^s \, dy
\]
and
\[
    B = 4\pi \sum_{m\geq 1} m a(m)  \sum_{0\leq \mu < |d|} \pfrac d\mu \cs(-2\pi m \mu/d) \int_0^\infty W_{0,ir}'(4\pi m y) y^s \, dy.
\] 
By Lemma~\ref{lem:gauss} we have $B=0$ and
\[
    \sum_{0\leq \mu < |d|} \pfrac d\mu \cs'(-2\pi m \mu/d) = \sqrt{|d|} \pfrac dm
    \times
    \begin{cases}
        -1 & \text{ if } \ep = 1 \text{ and } d<0, \\
        i & \text{ if } \ep = -1 \text{ and } d>0.
    \end{cases}
\]
It follows that
\begin{align}
    (\sgn d)A 
    &= 2\pi i^{\sigma} |d|^{\frac 12} \sum_{m\geq 1} \pfrac d{m} m a(m) \int_0^\infty W_{0,ir}(4\pi m y)y^s \, dy \\
    &= i^\sigma \pi^{-s-\frac 12} |d|^{\frac 12} \Gamma(\tfrac s2 + \tfrac{ir}{2} + \tfrac 34) \Gamma(\tfrac s2 - \tfrac{ir}{2} + \tfrac 34) L(\varphi,d,s+\tfrac 12).
\end{align}
By the same analytic continuation argument as before, we may set $s=0$ to obtain
\[
    \Tr_{d,d}^{\rho^2,\ep}(\varphi) = \tfrac {1}{2\pi} i^\sigma |d|^{\frac 12} |\Gamma(\tfrac 34 + \tfrac {ir}2)|^2 L(\varphi,d,\tfrac 12).
\]
This completes the proof of Theorem~\ref{thm:main-kohnen-zagier} in the case $\ep d < 0$.

\section{General discriminants}
\label{sec:atkin-lehner}

Here we generalize Theorem~\ref{thm:main-kohnen-zagier} by removing the condition $(d,N)=1$.
We first require some facts about the action of Atkin-Lehner involutions on quadratic forms.
Suppose that $\ell \mid\mid N$, i.e.~$\ell \mid N$ and $(\ell, N/\ell) = 1$.
An Atkin-Lehner matrix associated to $\ell$ is a matrix of the form
\[
    W_\ell = \pMatrix{\ell \alpha}{\beta}{N\gamma}{\ell \delta},
\]
where $\alpha,\beta,\gamma,\delta \in \Z$ and $\det W_\ell = \ell$.
These matrices act on quadratic forms via
\[
    (W_\ell Q)(x,y) = \frac{1}{\ell} Q(\ell \delta x - \beta y, - N\gamma x + \ell \alpha y).
\]
On classes in $\Gamma \backslash \mathcal Q_d$ this action does not depend on the choice of $\alpha,\beta,\gamma,\delta$.
Furthermore, if $N\mid a$ and $[a',b',c']=W_\ell[a,b,c]$ then $N\mid a'$ and
\[
    b' \equiv b(1 + \tfrac{2N}{\ell} \beta\gamma) \equiv b(-1 + 2\ell \alpha \delta) \pmod{2N}.
\]
It follows that
\[
    W_\ell : \mathcal Q^\rho_{d} \to \mathcal Q^{\psi(\ell)\rho}_{d},
\]
where $\psi(\ell) = 1 + \tfrac{2N}{\ell} \beta\gamma$.
It is not hard to check that $\psi(\ell)$ is the unique element of $\Z/2N\Z$ satisfying
\begin{equation} \label{eq:psi-def}
    \psi(\ell) \equiv 1\pmod{2N/\ell} \quad \text{ and } \quad \psi(\ell) \equiv -1 \pmod{2\ell}.
\end{equation}
Thus, $\psi(\ell)^2-1 = (\psi(\ell)-1)(\psi(\ell)+1)$ is divisible by $\frac{2N}{\ell} 2\ell = 4N$, i.e. $\psi(\ell)^2 \equiv 1\pmod{4N}$.

\begin{lemma} \label{lem:psi}
    Suppose that $r\in \Z/2N\Z$ with $r^2 \equiv 1\pmod{4N}$. Then there exists a unique divisor $\ell \mid\mid N$ such that $r \equiv \psi(\ell) \pmod{2N}$.
\end{lemma}

\begin{proof}
Write $N = \prod p^{e_p}$.
For odd primes $p$, since $r^2\equiv 1\pmod{p^{e_p}}$ we have $r \equiv \ep_p \pmod{p^{e_p}}$ where $\ep_p = \pm 1$.
If $2\mid N$, we have $r^2 \equiv 1 \pmod{2^{e_2+2}}$, so $r \equiv \ep_2 \pmod{2^{e_2+1}}$ for some $\ep_2 = \pm 1$.
The exact divisor $\ell$ corresponding to $r$ is given by
\[
    \ell = \prod_{\ep_p = -1} p^{e_p}.
\]
It is now straightforward to check, using \eqref{eq:psi-def} and the Chinese remainder theorem, that $r\equiv \psi(\ell) \pmod{2N}$, and that no other $\ell$ satisfies this congruence.
\end{proof}

\begin{lemma}
    Suppose that $d$ is a fundamental discriminant with $\rho^2 \equiv d\pmod{4N}$. 
    Let $g=(d,N)$. Then $g\mid\mid N$ and a complete set of representatives for $\Gamma\backslash \mathcal Q_{d^2}^{\rho^2}$ is given by
    \[
        \left\{ W_\ell [0,d,\mu] : 0\leq \mu < |d|, \ell \mid\mid g \right\}.
    \]
\end{lemma}

\begin{proof}
    If $p$ is an odd prime dividing $g$ then $d/p \equiv p(\rho/p)^2 \pmod{4N/p}$.
    If $p\mid 4N/p$ then we would have $d/p\equiv 0\pmod{p}$, which contradicts that $d$ is fundamental.
    So $p\mid\mid N$.
    If $2\mid g$ then $d\equiv 8,12\pmod{16}$, but neither of these are squares so $4\nmid N$.
    Thus $2 \mid\mid N$ and therefore $2\mid\mid g$.

    By Lemma~3.3 of \cite{ILT}, a complete set of representatives for $\Gamma\backslash \mathcal Q_{d^2}$ is given by
    \begin{equation} \label{eq:full-list-reps}
        \{W_\ell [0,d,\mu] : 0 \leq \mu < |d|, \ell \mid\mid N\}.
    \end{equation}
    The first part of \eqref{eq:psi-def} gives $\psi(\ell) = 1 + 2Nt/\ell$ for some $t\in \Z$, and inserting this into the second part yields $Nt/\ell \equiv -1\pmod{\ell}$.
    Thus $(t,\ell) = 1$.
    Since $\rho^2\equiv d\pmod{2N}$, the representative
    $W_\ell[0,d,\mu]$ belongs to $\mathcal Q_{d^2}^{\rho^2}$
    if and only if
    \[
        \psi(\ell)d\equiv d\pmod{2N}.
    \]
    This is equivalent to $2N\mid (\psi(\ell) - 1)d = 2Ntd/\ell$, i.e. $\ell \mid d$.
    Since $\ell\mid\mid N$ and $g=(d,N)\mid\mid N$, this is
    equivalent to $\ell\mid\mid g$, proving the lemma.
\end{proof}

Write
\[
    \Tr_{d,d}^{\rho^2,\ep}(\varphi) = \frac{1}{2\sqrt \pi} \sum_{Q\in \Gamma\backslash \mathcal Q_{d^2}^{\rho^2}} \chi_d(Q) F(Q,\varphi),
\]
where
\[
    F(Q,\varphi) =
    \begin{dcases}
        \int_{C_Q} \varphi(z) \frac{|dz|}{y} & \text{ if } \ep d > 0, \\
        \int_{C_Q} i^{-1} \partial_z \varphi(z) \, dz & \text{ if }\ep d < 0.
    \end{dcases}
\]
Note that in each case we have $F(W_\ell Q, \varphi) = F(Q,\varphi \circ W_\ell)$.
Furthermore, by \cite[P4 on p.~510]{GKZ} we have $\chi_d(W_\ell Q) = \chi_d(Q)$.
If $\varphi$ is a Hecke-Maass newform then it is an eigenform of all the Atkin-Lehner involutions, say $\varphi \circ W_\ell = w_\ell \varphi$ for $w_\ell = \pm 1$.
It follows that
\[
    \Tr_{d,d}^{\rho^2,\ep} (\varphi) = \frac{1}{2\sqrt \pi} \sum_{\ell \mid\mid g} w_\ell \sum_{0\leq \mu < |d|} \pfrac{d}{\mu} F(Q_\mu,\varphi),
\]
where $Q_\mu = [0,d,\mu]$.
If we assume that $w_\ell = 1$ for each $\ell\mid\mid g$, this simplifies to
\[
    \Tr_{d,d}^{\rho^2,\ep} (\varphi) = 2^{\nu(g)-1}\pi^{-\frac 12} \sum_{0\leq \mu < |d|} \pfrac{d}{\mu} F(Q_\mu,\varphi),
\]
where $\nu(g)$ is the number of distinct prime factors of $g$.
Thus we obtain the following generalization of Theorem~\ref{thm:main-kohnen-zagier}.

\begin{theorem} \label{thm:main-kohnen-zagier-gen} 
    Suppose that $\varphi$ is a Hecke-Maass newform on $\Gamma_0(N)$ with spectral parameter $r\in \R\setminus\{0\}$ satisfying $\varphi(-\bar z) = \ep \varphi(z)$.
    Suppose that $d$ is a fundamental discriminant and let $\mathfrak d = \frac{\ep d}{4N}$.
    Assume that $w_\ell = 1$ for each $\ell \mid\mid (d,N)$.
    Let $\rho \in \Z/2N\Z$ with $\rho^2 \equiv d\pmod{4N}$. 
    Then
    \begin{equation}
        \pi|d|\sum_{\psi \in \mathcal B(\varphi)} |b_\rho(\mathfrak d)|^2 =  2^{\nu((d,N))-1} N \langle \varphi,\varphi \rangle^{-1} \left|\Gamma\left(\tfrac 12 - \tfrac{\ep \sgn d}{4} + \tfrac{ir}{2}\right)\right|^2 L(\varphi,d,\tfrac 12).
    \end{equation}
\end{theorem}

\section{Generalization to higher weights} \label{sec:higher-weights}

In this section we briefly describe how to generalize the main results to higher weights, as in \cite{ILT}.
Here we primarily give proof sketches when the arguments are straightforward modifications of the arguments given above.
In particular, we will often simplify quotients of gamma functions using standard identities without comment.

\subsection{Differential operators}
Let $k$ be an even integer.
The weight $k$ slash operator acts on functions of the upper half-plane via
\[
    (f \sl_k \gamma)(z) = \pfrac{cz+d}{|cz+d|}^{-k} f\pfrac{az+b}{cz+d}, \qquad \gamma = \pMatrix abcd.
\]
Let $R_k$ and $L_k$ denote the usual weight $k$ raising and lowering operators
\begin{align}
    R_k &= \frac k2 + (z-\bar z)\frac{\partial}{\partial z}\\
    L_k &= \frac k2 + (z-\bar z)\frac{\partial}{\partial {\bar z}}.
\end{align}
See \cite[Section~4]{DFI} for their basic properties, including the relations
\begin{align}
    R_{k} (f\sl_k \gamma) &= (R_{k} f) \sl_{k+2} \gamma \\
    L_{k} (f\sl_k \gamma) &= (L_{k} f) \sl_{k-2} \gamma
\end{align}
from which they get their names.
The Laplacian satisfies
\begin{align}
    \Delta_k &= -R_{k-2}L_k - \tfrac k2(1-\tfrac k2) \label{eq:Delta-RL}
    \\
    &= -L_{k+2}R_k + \tfrac k2(1+\tfrac k2). \label{eq:Delta-RL-2}
\end{align}
From this it follows that
\begin{align}
    \Delta_{k-2}L_k &= L_k \Delta_k, \label{eq:Lk-intertwine} \\
    \Delta_{k+2}R_k &= R_k \Delta_k.
\end{align}
Repeated raising or lowering can produce a weight $0$ form from a weight $k$ form. 
Define
\[
    \Lambda_k = 
    \begin{cases}
        L_2\cdots L_{k-2} L_k & \text{ if } k > 0, \\
        R_{-2}\cdots R_{k+2} R_k & \text{ if } k < 0,
    \end{cases}
\]
and $\Lambda_0 = \operatorname{id}$.
Then in each case, $\Lambda_k f$ has weight $0$ if $f$ has weight $k$.

For a quadratic form $Q$ of discriminant $d>0$, the cycle integral along $C_Q$ of a weight $k$ function is given by
\[
    r_{Q,k}(f) = \int_{C_Q} u_Q(z)^{k/2} f(z) \, ds_Q,
\]
where $ds_Q = \frac{\sqrt{d} \, dz}{Q(z,1)}$ and
\[
    u_Q(z) = \frac{Q(z,1)}{|Q(z,1)|}.
\]
The following lemma shows how the raising and lowering operators interact with cycle integrals (a similar identity with the usual weight $k$ automorphy factor appears in \cite{AS.20}).

\begin{lemma} \label{lem:integral-raise-lower}
    If $C_Q$ is a closed geodesic or if $G$ decays at least polynomially at the endpoints of $C_Q$ then
    \begin{equation} \label{eq:integral-raise-lower}
    r_{Q,k+2}(R_{k}G) = -r_{Q,k-2}(L_{k}G).
    \end{equation}
\end{lemma}

\begin{proof}
A calculation shows that for any $G$ of weight $k$ we have (along $C_Q$)
\[
    d(2i u_Q^{k/2} G) = (u_Q^{k/2+1} R_{k}G + u_Q^{k/2-1}L_{k}G) ds_Q.
\]
The left-hand side integrates to zero, thus \eqref{eq:integral-raise-lower} holds.
\end{proof}

Repeated application of \eqref{eq:integral-raise-lower} relates weight $k$ cycle integrals to weight $0$ cycle integrals.

\begin{lemma} \label{lem:rQ0-rQk} 
Suppose that $F$ has weight $k$.
If $k\equiv 0\pmod{4}$ then
    \[
        r_{Q,0}(\Lambda_{k} F) = r_{Q,k}\left( \prod_{j=1}^{|k|/4} (\Delta_{k}-2j(2j-1)) F \right).
    \]
If $k\equiv 2\pmod{4}$ then
    \[
        r_{Q,k} \left( \prod_{j=1}^{\lfloor |k|/4\rfloor} (\Delta_{k}-2j(2j+1)) F \right) = 
        \begin{cases}
            r_{Q,2}(L_4L_6\cdots L_{k}F) & \text{ if } k > 0, \\
            r_{Q,-2}(R_{-4}R_{-6}\cdots R_{k}F) & \text{ if } k < 0.
        \end{cases}
    \]
\end{lemma}

\begin{proof} 
Suppose $H$ has weight $k$ and let $G = L_{k}H$ in \eqref{eq:integral-raise-lower}. 
Then by \eqref{eq:Delta-RL} we have
\[
    r_{Q,k-4}(L_{k-2}L_{k}H) = -r_{Q,k}(R_{k-2}L_{k}H) = r_{Q,k}((\Delta_k - \tfrac k2(\tfrac k2-1))H).
\]
So for any $H_j$ of weight $4j$ we have
\[
    r_{Q,4j-4}(L_{4j-2}L_{4j}H_j) = r_{Q,4j}((\Delta_{4j}-2j(2j-1))H_j).
\]
We apply this for $j=1,2,\ldots,m$, at each step replacing $H_j$ by $L_{4j+2}L_{4j+4}H_{j+1}$, and using \eqref{eq:Lk-intertwine}, to obtain
\begin{align*}
    r_{Q,0}(L_2L_4 H_1) &= r_{Q,4}((\Delta_4-2)H_1), \\
    r_{Q,0}(L_2L_4L_6 L_8 H_2) &= r_{Q,8}((\Delta_8-12)(\Delta_8-2)H_2), \\
    &\ \vdots \\
    r_{Q,0}(\Lambda_{4m} H_{m}) &= r_{Q,4m}\left( \prod_{j=1}^m (\Delta_{4m}-2j(2j-1)) H_{m} \right).
\end{align*}
This proves the lemma in the case $k\equiv 0\pmod{4}$.
The other cases are similar.
\end{proof}

\subsection{The weight $k$ Poincar\'e series}

The weight $k$ analogue of the Selberg Poincar\'e series defined in Section~\ref{sec:scalar} is
\begin{equation}
    P_{m,k}(z,s) = \sum_{\gamma \in \Gamma_\infty \backslash \Gamma} \left( y^s e^{-2\pi|m|y} e(mx) \right) \sl_k \gamma.
\end{equation}
When $m\neq 0$, a standard argument shows that this function decays at every cusp; specifically, if $\sigma_{\mathfrak a}$ satisfies $\sigma_{\mathfrak a}\infty = \mathfrak a$ then for $\re(s) > 1$ we have
\begin{equation}
    (P_{m,k} \sl_{k} \sigma_{\mathfrak a})(x+iy,s) \ll_{m,k,s} y^{1-\re(s)} \qquad \text{ as } y\to \infty.
\end{equation}
In particular, the condition of Lemma~\ref{lem:integral-raise-lower} is satisfied for $G(z) = P_{m,k}(z,s)$ when $\re(s) > 1$.

The next proposition shows that $P_{m,k}(z,s)$ is essentially mapped to the weight $0$ Poincar\'e series $P_{m,0}(z,s)$ under the appropriate raising or lowering operator.
Define $g_0(s) = 1$ and
\[
    g_k(s) = 
    \begin{cases}
        \left(\tfrac k2-s\right)\left(\tfrac {k-2}2-s\right)\cdots \left(1-s\right) & \text{ if } k>0, \\
        \left(\tfrac k2+s\right)\left(\tfrac {k+2}2+s\right)\cdots \left(-1+s\right) & \text{ if } k < 0.
    \end{cases}
\]

\begin{proposition} \label{prop:lower-raise-poincare}
    For each $k$ there exists a function $f_k(y,s)$ that is a polynomial in both $y$ and $s$ such that
    \begin{equation}
        \Lambda_k P_{m,k}(z,s) = g_k(s) P_{m,0}(z,s) + \sum_{\gamma \in \Gamma_\infty \backslash \Gamma} \left(y^{s+1} f_k(y,s) e^{-2\pi |m| y} e(mx)\right) \sl_0 \gamma.
    \end{equation}
\end{proposition}

It is now straightforward to obtain the weight $k$ analogue of Proposition~\ref{prop:trace-of-selberg-poincare-1}.

\begin{proposition} \label{prop:trace-of-selberg-poincare-1-weight-k}
    Let $d,D$ be discriminants such that $dD\equiv \rho^2 \pmod{4N}$ and assume that $D$ is a fundamental discriminant. 
    If $dD<0$ then
    \begin{equation} \label{eq:trace-of-selberg-poincare-1-vec}
        \Res_{s=\frac 12+ir}\sum_{Q\in \Gamma\backslash \mathcal Q^\rho_{dD}} \frac{\chi_D(Q)}{|\Gamma_Q|} \Lambda_k P_{m,k}(z_Q,s) = g_k(\tfrac 12+ir) \frac{|dD|^{\frac 14+\frac{ir}{2}}}{(2N)^{\frac 12+ir}} \Res_{s=\frac 12+ir} \sum_{c=1}^\infty \frac{T_m^\rho(d,D,c)}{c^s}.
    \end{equation}
\end{proposition}

In order to obtain the generalizations of Propositions~\ref{prop:trace-of-selberg-poincare-2} and \ref{prop:trace-of-selberg-poincare-3}, we use Lemma~\ref{lem:rQ0-rQk}.
A straightforward calculation gives
\begin{equation} \label{eq:Delta-k-Pmk}
    \left(\Delta_k + s(1-s)\right) P_{m,k}(z,s) = 2\pi (km-2|m|s) P_{m,k}(z,s+1).
\end{equation}
If $0 < \re s < 1$ then $P_{m,k}(z,s+1)$ is holomorphic at $s$.
Thus
\[
    \Res_{s=\frac 12+ir}\Delta_k P_{m,k}(z,s) = -(\tfrac 14+r^2) \Res_{s=\frac 12+ir} P_{m,k}(z,s).
\]
For convenience, set 
\[
    h_k(\tfrac 12+ir) = 
    \begin{dcases}
        (-1)^{k/4}\prod_{j=1}^{|k|/4} (\tfrac 14+r^2+2j(2j-1)) & \text{ if }k\equiv 0\pmod{4}, \\
        (-1)^{\lfloor |k|/4 \rfloor}\prod_{j=0}^{\lfloor |k|/4\rfloor} (\tfrac 14+r^2+2j(2j+1)) & \text{ if }k\equiv 2 \pmod{4}.
    \end{dcases}
\]

\begin{proposition} \label{prop:residue-trace-Pmk}
    We have
    \begin{equation}
        \Res_{s=\frac 12+ir} \sum_{Q\in \Gamma\backslash \mathcal Q_{dD}^\rho} \chi_D(Q) r_{Q,k}( P_{m,k}(\cdot,s)) = C_k(r) \Res_{s=\frac 12+ir}\sum_{c\neq 0} \frac{(\sgn c)^{k/2}T_m^\rho(d,D,c)}{|c|^s},
    \end{equation}
    where
    \[
        C_k(r) = \sqrt{\pi} \frac{|dD|^{\frac 14+\frac {ir}2}}{(2N)^{\frac 12+ir}} \frac{g_k(\frac 12+ir)}{h_k(\frac 12+ir)} \times 
        \begin{dcases}
            \frac{\Gamma(\frac 14+ \frac {ir}2)}{\Gamma(\frac 34+\frac {ir}2)} & \text{ if } k \equiv 0 \pmod{4}, \\
            -2(\sgn k)\frac{\Gamma(\frac 34+ \frac {ir}2)}{\Gamma(\frac 14+\frac {ir}2)} & \text{ if } k \equiv 2 \pmod{4}.
        \end{dcases}
    \]
\end{proposition}

\begin{proof}
    Suppose first that $k\equiv 0\pmod{4}$. 
    Then by Lemma~\ref{lem:rQ0-rQk}, Proposition~\ref{prop:lower-raise-poincare}, and \eqref{eq:Delta-k-Pmk}, we have
    \[
        \Res_{s=\frac 12+ir} r_{Q,k}( P_{m,k}(\cdot,s)) = \frac{g_k(\frac 12+ir)}{h_k(\frac 12+ir)} \Res_{s=\frac 12+ir} \int_{C_Q} P_{m,0}(z,s) \, \frac{|dz|}{y}.
    \]
    The desired formula follows from Proposition~\ref{prop:trace-of-selberg-poincare-2} in this case. 

    Now suppose that $k\equiv 2\pmod{4}$ and $k>0$.
    In this case we apply Lemma~\ref{lem:rQ0-rQk} with $F=\Delta_k P_{m,k}$.
    Since $L_k\Delta_k = \Delta_{k-2}L_k$ and since $\Delta_2 = -R_0L_2$, we obtain
    \[
        \Res_{s=\frac 12+ir} r_{Q,k}( P_{m,k}(\cdot,s)) = \frac{g_k(\frac 12+ir)}{h_k(\frac 12+ir)} \Res_{s=\frac 12+ir} r_{Q,2}(R_0 P_{m,0}(\cdot,s)).
    \]
    A calculation shows that for any $\Gamma$-invariant $f$, we have
    \[
        r_{Q,2}(R_0 f) = 2i \int_{C_Q} \partial_z f(z) \, dz.
    \]
    The desired formula follows from Proposition~\ref{prop:trace-of-selberg-poincare-3} in this case. 

    If $k\equiv 2 \pmod{4}$ and $k<0$, we again take $F=\Delta_k P_{m,k}$ and use \eqref{eq:integral-raise-lower} to prove the claim.
\end{proof}

A straightforward calculation yields the simpler formula
\begin{equation} \label{eq:Ckr-simpler}
    C_k(r) = (-1)^{k/2} \frac{2\pi |dD|^{\frac 14+\frac{ir}{2}}}{(4N)^{\frac 12+ir}} \frac{\Gamma(\frac 12+ir)}{\Gamma(\frac 34+\frac{ir}{2}-\frac k4)\Gamma(\frac 34+\frac{ir}{2}+\frac k4)}.
\end{equation}

\subsection{Residues of modified Poincar\'e series}
\label{sec:9-residues}

We now compute the residue at a spectral point $s=\frac 12+ir$ to obtain integral weight forms from the Selberg Poincar\'e series.
Let $\mathcal U_{k,r}$ denote the vector space of Maass cusp forms of weight $k$ with spectral parameter $r$, and let $\mathcal H_{k,r}$ be any orthogonal basis for $\mathcal U_{k,r}$.
Each $\varphi \in \mathcal H_{k,r}$ has a Fourier expansion of the form
\[
    \varphi(z) = \sum_{n\neq 0} a(n) W_{\frac k2\sgn(n),ir}(4\pi |n|y) e(nx).
\]
We may assume that $\varphi$ is an eigenfunction of the involution\footnote{This operator applies normalized raising/lowering operators to map from weight $k$ to weight $-k$, then applies the map $z\mapsto -\bar z$.} $Q$ described in Section~4 of \cite{DFI}.
Let $\ep \in \{-1,1\}$ be the corresponding eigenvalue.
Then by \cite[(4.70)]{DFI} we have
\begin{equation} \label{eq:a(-m)-vs-a(m)}
    a(-m) = \ep \frac{\Gamma(\frac 12+ir+\frac {k}2)}{\Gamma(\frac 12+ir-\frac {k}2)} a(m).
\end{equation}
We say that $\varphi$ is even (resp.~odd) if $\ep=1$ (resp.~$\ep=-1$).
By the functional relation $\Gamma(z+1) = z\Gamma(z)$, the quotient of gamma functions appearing in \eqref{eq:a(-m)-vs-a(m)} is real-valued:
    \[
        \frac{\Gamma(\frac 12+ir+\frac {k}2)}{\Gamma(\frac 12+ir-\frac {k}2)} = (-1)^{k/2} \prod_{j=0}^{|k|/2-1} \left(r^2 + (j+\tfrac 12)^2\right)^{(\sgn k)}. 
    \]

For $\ep = \pm 1$ and $(-1)^\sigma = \ep$ with $\sigma \in \{\frac k2, \frac k2+1\}$, define the  modified Selberg Poincar\'e series
\[
    P_{m,k}^\ep(z,s) = \tfrac 12\left(i^{-\sigma} P_{m,k}(z,s) + i^\sigma P_{-m,k}(z,s)\right).
\]
Let $\mathcal U_{k,r}^\ep$ denote the subspace of $\mathcal U_{k,r}$ comprising forms with $Q$-eigenvalue $\ep$, and let $\mathcal H_{k,r}^\ep$ be a corresponding orthogonal basis.
These forms appear as residues of the modified Selberg Poincar\'e series.

\begin{proposition} \label{prop:residue-Pmkep}
    If $r \neq 0$ is such that $\mathcal U_{k,r} \neq \{0\}$ then for positive $m$, the function $P_{m,k}^\ep(z,s)$ has at most a simple pole at $s=\frac 12+ir$ with residue
    \[
        \Res_{s=\frac 12+ir} P_{m,k}^\ep(z,s) 
        = 
        i^{-\sigma}(4\pi m)^{\frac 12-ir} \frac{\Gamma(2ir)}{\Gamma(\frac 12+ir-\frac k2)} \sum_{\varphi \in \mathcal H_{k,r}^\ep} \frac{\bar a(m)}{\langle \varphi,\varphi \rangle} \varphi(z).
    \]
\end{proposition}

\begin{proof}
    A straightforward modification of the proof of Proposition~\ref{prop:poincare-residue-0} yields
    \begin{equation}\label{residue-Pm-weight-k}
    \Res_{s=\frac 12+ir} P_{m,k}(z,s) 
    = (4\pi|m|)^{\frac 12-ir} \frac{\Gamma(2ir)}{\Gamma(\frac 12+ir-\sgn(m)\frac k2)} \sum_{\varphi \in \mathcal H_{k,r}} \frac{\bar a(m)}{\langle \varphi,\varphi \rangle} \varphi(z).
\end{equation}
    Therefore the corresponding formula for the residue of $P_{m,k}^\ep(z,s)$ involves
    \[
         \frac 12 \left(\frac{\bar a(m)}{\Gamma(\frac 12+ir-\frac k2)} + \frac{\ep \bar a(-m)}{\Gamma(\frac 12+ir+\frac k2)}\right),
    \]
    which, by \eqref{eq:a(-m)-vs-a(m)}, equals $\Gamma(\frac 12+ir-\frac k2)^{-1}\bar a(m)$ if $\varphi \in \mathcal H_{k,r}^\ep$, zero otherwise.
\end{proof}

For the remainder of the calculation, we assume that $k>0$ in order to simplify the formulas and reduce the number of cases that need to be displayed here. 
In the case $k<0$, the arguments are the same but the constants change.

We are now ready to define the trace of a weight $k>0$ form $f$.
If $dD<0$, set
\[
    \Tr_{D,d}^{\rho,\ep}(f) = \sum_{Q\in \Gamma \backslash \mathcal Q_{dD}^\rho} \frac{\chi_D(Q)}{|\Gamma_Q|} \Lambda_k f(z_Q),
\]
and if $dD>0$, set
\[
    \Tr_{D,d}^{\rho,\ep}(f) = \frac{1}{2\sqrt \pi}\sum_{Q\in \Gamma \backslash \mathcal Q_{dD}^\rho} \chi_D(Q) \times 
    \begin{dcases}
        r_{Q,k}(f) & \text{ if } (-1)^{k/2}\ep D > 0, \\
        -\frac 12 r_{Q,k+2}(R_k f) & \text{ if } (-1)^{k/2} \ep D < 0.
    \end{dcases}
\]

We apply Proposition~\ref{prop:residue-Pmkep} to Proposition~\ref{prop:residue-trace-Pmk} to obtain traces of Maass cusp forms.
As in Section~\ref{sec:residues}, integrals over infinite geodesics are understood by meromorphic continuation;
their residues are the convergent integrals of the
cusp form residues.
Let $m>0$.
If $dD<0$ then we immediately obtain
\begin{equation} \label{eq:wt-k-tr-phi=res-cm}
    \sum_{\varphi \in \mathcal H_{k,r}^\ep} \frac{\bar a(m)}{\langle \varphi,\varphi \rangle} \Tr_{D,d}^{\mu \rho, \ep}(\varphi) = 2^{\frac k2}A_k(r) \Res_{s=\frac 12+ir} \sum_{c>0} \frac{\re(i^{-\sigma}T_m^{\mu\rho}(d,D,c))}{c^s},
\end{equation}
where
\[
    A_k(r) = \frac{i^\sigma(-1)^{\frac k2}}{2^{\frac k2}\sqrt \pi \, m \Gamma(ir)}\pfrac{\pi m \sqrt{|dD|}}{2N}^{\frac 12+ir}.
\]
Now suppose that $dD>0$.
In the case $(-1)^{k/2}\ep D > 0$, the argument given in the proof of Proposition~\ref{prop:trace-modified-selberg-kloo-zeta} yields
\begin{equation} \label{eq:wt-k-tr-phi=res}
    \sum_{\varphi \in \mathcal H_{k,r}^\ep} \frac{\bar a(m)}{\langle \varphi, \varphi \rangle} \Tr_{D,d}^{\mu\rho,\ep}(\varphi) 
    = A_k(r) \frac{\Gamma(\frac 14+\frac{ir}{2}-\frac k4)}{\Gamma(\frac 34+\frac{ir}{2}+\frac k4)} 
    \Res_{s=\frac 12+ir}\sum_{c>0} \frac{\re (i^{-\sigma}T_m^{\mu\rho}(d,D,c))}{c^s}.
\end{equation}
If $(-1)^{k/2}\ep D<0$ then $(-1)^{(k+2)/2}\ep D > 0$, so we will use \eqref{eq:wt-k-tr-phi=res} with $k$ replaced by $k+2$.
By the discussion surrounding Proposition~4.3 of \cite{DFI}, the raising operator $R_k$ is an isomorphism $\mathcal U_{k,r} \to \mathcal U_{k+2,r}$ satisfying (for $m>0$)
\[
    a_{R_k\varphi}(m) = - a_{\varphi}(m) \quad \text{ and }\quad \langle R_k\varphi, R_k \varphi \rangle  = c_k\langle \varphi, \varphi \rangle,
\]
where $c_k = \frac 14+r^2+\frac k2(\frac k2+1)$.
It follows that
\begin{equation}
    \sum_{\varphi \in \mathcal H_{k,r}^\ep} \frac{\bar a(m)}{\langle \varphi, \varphi \rangle} \Tr_{D,d}^{\mu\rho,\ep}(\varphi) 
    = A_k(r) \frac{\Gamma(\frac 34+\frac{ir}{2}-\frac k4)}{\Gamma(\frac 14+\frac{ir}{2}+\frac k4)} \Res_{s=\frac 12+ir}\sum_{c>0} \frac{\re (i^{-\sigma}T_m^{\mu\rho}(d,D,c))}{c^s}
\end{equation}
when $(-1)^{k/2}\ep D < 0$.

\subsection{The Kloosterman Zeta function}
\label{sec:9-kloo-zeta}
Let $L=\Z$ with bilinear form \[(x,y) = 2(-1)^{k/2}\ep N xy\] and recall that $\sigma \in \{\frac k2, \frac k2+1\}$ satisfies $(-1)^\sigma = \ep$.
Suppose that $D\equiv \rho^2 \pmod{4N}$ and $d\equiv \mu^2\pmod{4N}$ with $D$ fundamental. 
Let $\mathfrak D = (-1)^{k/2}\frac{\ep D}{4N}$ and $\mathfrak d = (-1)^{k/2}\frac{\ep d}{4N}$.
Then Theorem~2.1 of \cite{AAW} in weight $\frac {k+1}2$ gives
\[
    i^{-\sigma}T_{m}^{\mu\rho}(d,D,c) = \sqrt{2N} \sum_{u\mid(m,c)} \pfrac Du \sqrt{\frac uc} S_{(-1)^{k/2+1}\ep\rho \frac mu, \mu}\left( \mathfrak D \frac{m^2}{u^2}, \mathfrak d, \frac cu \right).
\]
Observe that 
\[
    \re(i^{-\sigma} T_{m}^{\mu\rho}(d,D,c)) = \ep^{k/2} \re(i^{-\sigma} T_{(-1)^{k/2+1}\ep m}^{\mu\rho}(d,D,c))
\]
because replacing $m$ by $-m$ in $T_m^{\mu\rho}(d,D,c)$ conjugates the sum.
It follows that
\[
    \sum_{c>0} \frac{\re (i^{-\sigma}T_m^{\mu\rho}(d,D,c))}{c^s} = \ep^{k/2} \sqrt{2N} \sum_{u\mid m} \pfrac Du u^{-s} Z_{\rho \frac mu,\mu}\left(\mathfrak D \frac {m^2}{u^2}, \mathfrak d, \frac s2+\frac 14 \right).
\]

We now closely follow the arguments of Section~\ref{sec:residues}.
Proposition~\ref{prop:Residue-Kloosterman-Zeta} in weight $\frac{k+1}{2}$ at spectral parameter $\frac r2$ yields
\[
    \sum_{\varphi \in \mathcal H_{k,r}^\ep} \frac{\bar a(m)}{\langle \varphi, \varphi \rangle} \Tr_{D,d}^{\mu\rho,\ep}(\varphi) = B_k(r) |dD|^{\frac 34}  \sqrt m \sum_{u\mid m} \pfrac Du u^{-\frac 32} \sum_{\psi \in \mathcal B_{r}} \overline{b_{\rho \frac mu}}\left(\mathfrak D \frac {m^2}{u^2}\right) b_{\mu}(\mathfrak d),
\]
where $\mathcal B_{r}$ is an orthonormal basis of $\mathcal V_{\frac{k+1}{2},\frac r2}(\rho_L)$, the $(\alpha,\mathfrak n)$ coefficient of $\psi \in \mathcal B_{r}$ is $b_{\alpha}(\mathfrak n)$, and
\[
    B_k(r) = \frac{i^\sigma(-\ep)^{k/2}}{N} \times
    \begin{dcases}
        1 & \text{ if }dD<0, \\
        2^{-k/2} & \text{ if }dD>0 \text{ and }(-1)^{k/2}\ep D>0, \\
        2^{k/2}\frac{\Gamma(\frac 12+ir-\frac k2)}{\Gamma(\frac 12+ir+\frac k2)} & \text{ if }dD>0 \text{ and }(-1)^{k/2}\ep D<0. 
    \end{dcases}
\]
We define the positively indexed Shimura lift coefficients by equation \eqref{Shimura-Fourier-Coeff-def} and extend to negative $m$ by \eqref{eq:a(-m)-vs-a(m)}.
Then for all nonzero $m\in \Z$ we have
\[
    \sum_{\varphi \in \mathcal H_{k,r}^\ep} \frac{\bar a(m)}{\langle \varphi, \varphi \rangle} \Tr_{D,d}^{\mu\rho,\ep}(\varphi) = B_k(r) |dD|^{\frac 34} \sum_{\psi\in \mathcal B_{r}} \overline{a}_D(m) b_\mu (\mathfrak d).
\]

The remainder of the argument now follows the end of Section~\ref{sec:residues} very closely, and we obtain the final formula
\begin{equation}
    \langle \varphi,\varphi \rangle^{-1} \Tr_{D,d}^{\mu\rho,\ep}(\varphi) = B_k(r) |dD|^{\frac 34}\sum_{\psi\in \mathcal B(\varphi)} \overline{b}_{\rho}(\mathfrak D) b_\mu(\mathfrak d),
\end{equation}
where $\mathcal B(\varphi)$ is an orthonormal basis of the subspace of $\mathcal V_{\frac{k+1}{2},\frac r2}(\rho_L)$ comprising cusp forms $\psi$ satisfying $\Shim_{D}^\rho \psi = b_\rho(\mathfrak D)\varphi$, chosen to be simultaneous eigenforms for $T_{p^2}$ with $p\nmid 2N$.

\section*{Acknowledgments}
This project started at the International Centre for Theoretical Sciences (ICTS) meeting on Harmonic Maass forms, mock modular forms and their applications ({\tt ICTS/hmmf2025/06}).
The authors are grateful to ICTS for organizing the meeting and creating a collaborative atmosphere where the authors could meet and begin this project.

\printbibliography    

\end{document}